\documentclass[11pt,reqno]{amsart}
\usepackage{amsmath,amssymb,amsthm,amsfonts,upref}
\usepackage{enumerate,mathtools}
\usepackage[T1]{fontenc}
\usepackage{newpxtext}
\usepackage{newpxmath}
\usepackage{microtype}
\usepackage{color,indentfirst}
\usepackage[colorlinks=true,linkcolor=red,citecolor=red,urlcolor=magenta]{hyperref}
\ifdefined\pdfglyphtounicode
    \pdfglyphtounicode{IJ}{0049 004A}
\fi
\hypersetup{
    pdftitle={Sharp bounds for Schur multipliers of Marcinkiewicz type},
    pdfauthor={Sijie Luo, Run Zhang, Dejian Zhou},
    pdfsubject={Sharp bounds for Schur multipliers on Schatten classes and the noncommutative dyadic Burkholder-Gundy inequality},
    pdfkeywords={Schur multipliers, Marcinkiewicz multipliers, Schatten classes, noncommutative martingales, Littlewood--Paley inequalities}
}

\numberwithin{equation}{section}
\newtheorem{theorem}{Theorem}[section]
\newtheorem{proposition}[theorem]{Proposition}
\newtheorem{lemma}[theorem]{Lemma}
\newtheorem{corollary}[theorem]{Corollary}
\theoremstyle{definition}

\newtheorem{example}[theorem]{Example}
\newtheorem{remark}[theorem]{Remark}

\newcommand{\norm}[2]{\left\Vert #1\right\Vert_{#2}}
\newcommand{\M}{{\mathcal{M}}}
\newcommand{\E}{{\mathcal{E}}}
\newcommand{\N}{{\mathcal{N}}}
\newcommand{\C}{{\mathcal{C}}}
\newcommand{\A}{{\mathcal{A}}}
\newcommand{\indicator}{\mathbf{1}}
\makeatletter

\newcommand{\Rmnum}[1]{\expandafter\@slowromancap\romannumeral #1@}
\makeatother

\begin{document}

\title[]{Sharp bounds for Schur multipliers of Marcinkiewicz type}
\author[Luo]{Sijie Luo}
\address{Sijie Luo \\ School of Mathematics and Statistics, HNP-LAMA, Central South University, Changsha 410083,~China}
\email{sijieluo@csu.edu.cn}

\author[Zhang]{Run Zhang}
\address{Run Zhang \\ School of Mathematics and Statistics, HNP-LAMA, Central South University, Changsha 410083,~China}
\email{zhangrun@csu.edu.cn}

\author[Zhou]{Dejian Zhou}
\address{Dejian Zhou \\ School of Mathematics and Statistics, HNP-LAMA, Central South University, Changsha 410083,~China}
\email{zhoudejian@csu.edu.cn}


\begin{abstract}
    We determine the optimal dependence on $p$ in the Marcinkiewicz theorem for Schur multipliers on Schatten classes, answering a question of Chuah, Liu and Mei~\cite{clm2025}. Precisely, for the Marcinkiewicz type Schur multiplier $M_m$, we prove that
    \begin{equation*}
        \norm{M_m}{S_p\to S_p}\le C(p^*)^{3/2},\qquad 1<p<\infty,
    \end{equation*}
    where $p^*=\max\{p,p/(p-1)\}$. The estimate extends uniformly to matrices with entries in noncommutative $L_p$-spaces. A key ingredient in our proof is a sharp Burkholder--Gundy inequality for operator-valued dyadic martingales.
\end{abstract}
\maketitle
\section{Introduction}
In a series of papers in the 1930s, Littlewood and Paley~\cite{lp1931,lp1936,lp1937} established the celebrated Littlewood--Paley inequality
\begin{equation}\label{eq:littlewood paley theory}
    \norm{\left(\sum_{I\in\mathcal{I}}|\mathcal{P}_I f|^2\right)^{1/2}}{L_p(\mathbb{T})}
    \le A_p\norm{f}{L_p(\mathbb{T})},\qquad 1<p<\infty,
\end{equation}
where $\mathcal{I}=\left\{\{0\},\pm\bigl([2^{k-1},2^k)\cap\mathbb{Z}\bigr):k\ge1\right\}$ and $\mathcal{P}_I$ is the Littlewood-Paley projection associated with $I$, defined by $\widehat{\mathcal{P}_I(f)}=\chi_I\hat{f}$. In 1939, drawing on Littlewood--Paley theory, Marcinkiewicz~\cite{marcinkiewicz1939} proved the multiplier theorem that now bears his name. More precisely, for every scalar sequence $\lambda=(\lambda_n)_{n\in\mathbb{Z}}$ satisfying
\begin{equation*}
    V(\lambda):=\norm{\lambda}{\ell_\infty(\mathbb{Z})}
    +\sup_{k\ge1}\sum_{2^{k-1}\le |n|<2^k}|\lambda_{n+1}-\lambda_n|<\infty,
\end{equation*}
the associated Fourier multiplier $T_\lambda$, defined by $(T_\lambda f)(t)=\sum_{n\in\mathbb{Z}}\lambda_n\hat{f}(n)e^{2\pi int}$, satisfies
\begin{equation}\label{eq:marcinkiewicz thm}
    \norm{T_\lambda f}{L_p(\mathbb{T})}
    \le B_pV(\lambda)\norm{f}{L_p(\mathbb{T})},\qquad 1<p<\infty,
\end{equation}
for every trigonometric polynomial $f$. Many mathematicians have since contributed to the development of Littlewood--Paley theory and the theory of Fourier multipliers (see, for instance,~\cite{mikhlin1956,stein1958,stein1970,stein1982}).

As Bourgain notes in \cite{bourgain1989}, the problem of determining the optimal order of $A_p$ in \eqref{eq:littlewood paley theory} arose from his discussions with Burkholder. In 1989, Bourgain~\cite[Theorems~1 and~2]{bourgain1989} proved the sharp estimates
\begin{equation}\label{eq:sharp-ap}
    A_p\approx (p-1)^{-3/2}\quad\mbox{as }p\to1^+
    \qquad\mbox{and}\qquad
    A_p\approx p\quad\mbox{as }p\to\infty.
\end{equation}
An application of Khintchine’s inequality to this result immediately yields the optimal constant for Marcinkiewicz multipliers. More precisely, the $B_p$ in~\eqref{eq:marcinkiewicz thm} satisfies
\begin{equation}\label{eq:sharp-bp}
    B_p\approx (p^*)^{3/2},\qquad\mbox{where}\, p^*=\max\{p,p/(p-1)\}.
\end{equation}
On the other hand, Tao and Wright~\cite[Theorem~1.2]{tw2001} established the first sharp local endpoint estimate in 2001. They showed that on $\mathbb{R}$ these multipliers map $L\log^{1/2}L$ locally into weak $L_1$. Recently, Bakas et al.~\cite[Theorem~A]{bcpv2025} established the corresponding global distributional estimate. Interpolating this endpoint estimate with the $L_2$ bound also yields the sharp upper bound of order $(p-1)^{-3/2}$ as $p\to1^+$.
For related results and discussion, see Chuah et al.~\cite[Remark~5.4]{clm2025} and, in the multiparameter setting, Bakas and Parissis~\cite[Corollary~1.4]{bp2026}. For some of the many applications of Littlewood--Paley theory and the Marcinkiewicz multiplier theorem, we refer the reader to~\cite{fs1972,ps2011,sz1964}. In a related direction, Sukochev et al.~\cite{syzz2025} obtained sharp distributional estimates for Marcinkiewicz multipliers and the Littlewood--Paley square function on $\mathbb{R}$.

The estimates for classical Fourier multipliers lead naturally to the corresponding problem for Schur multipliers. Let $A\in B(\ell_2(\mathbb{Z}))$ and write $A=(A_{ij})_{i,j\in\mathbb{Z}}$ for its matrix representation with respect to the standard orthonormal basis. Given a bounded function $m:\mathbb{Z}^2\to\mathbb{C}$, the \emph{Schur multiplier} $M_m$ with symbol $m$ is defined by
\begin{equation}\label{eq:schur multiplier}
    M_m A=\bigl(m(i,j)A_{ij}\bigr)_{i,j\in\mathbb{Z}}.
\end{equation}
For $1\le p<\infty$, let $S_p=S_p(\ell_2(\mathbb{Z}))$ denote the Schatten $p$-class.
A fundamental problem in the theory of Schur multipliers is to find sufficient conditions on the symbol $m$ that guarantee the boundedness of $M_m$ on $S_p$.
An important special case arises when the symbol $m$ is of Toeplitz type, that is, $m(i,j)=\lambda_{i-j}$ for some bounded sequence $\lambda=(\lambda_n)_{n\in\mathbb{Z}}$. In this case, the Fourier--Schur transference principle~\cite{cdls2015,nr2011} allows one to deduce the boundedness of $M_m$ on $S_p$ from that of $T_\lambda$ on $L_p(\mathbb{T};S_p)$. Here, $T_\lambda$ acts on each matrix entry as a Fourier multiplier. In particular, Bourgain's vector-valued Marcinkiewicz multiplier theorem~\cite{bourgain1986} implies that $M_m$ is bounded on $S_p$, $1<p<\infty$, whenever $\lambda$ satisfies the classical Marcinkiewicz condition. We refer the reader to~\cite{cw2019,cxy2013,dg2005} for further results on the boundedness of Toeplitz-type Schur multipliers on $S_p$.

Beyond the Toeplitz case, the boundedness of Schur multipliers on $S_p$, $1<p<\infty$, has long been a challenging problem. Conde-Alonso et al.~\cite{cgpt2023} made a major breakthrough by establishing a H\"ormander--Mikhlin theorem for Schur multipliers, thereby settling a conjecture of de la Salle~\cite{dls2020}. Shortly afterwards, Chuah et al.~\cite{clm2025} established a Marcinkiewicz multiplier theorem for Schur multipliers. They view each row and column of $m$ as a sequence with the diagonal entry at index $0$. All these sequences are required to satisfy the classical Marcinkiewicz condition with a common bound. To state their result, let
\begin{equation*}
    J_k=\{n\in\mathbb{Z}:2^{k-1}\le |n|<2^k\},\qquad k\ge1.
\end{equation*}
For a bounded symbol $m:\mathbb{Z}^2\to\mathbb{C}$, put
\begin{equation}\label{eq:marcinkiewicz condition}
    \begin{aligned}
        V_1(m)&=\sup_{t\in\mathbb{Z},\,k\ge1}
        \sum_{n\in J_k}|m(t+n+1,t)-m(t+n,t)|,\\
        V_2(m)&=\sup_{s\in\mathbb{Z},\,k\ge1}
        \sum_{n\in J_k}|m(s,s+n+1)-m(s,s+n)|,\\
        V(m)&=\|m\|_{\ell_\infty(\mathbb{Z}^2)}+V_1(m)+V_2(m).
    \end{aligned}
\end{equation}
We say that $m$ satisfies the \emph{Marcinkiewicz condition} if $V(m)<\infty$.
\begin{theorem}[{\rm\cite[Theorem~1.1]{clm2025}}]\label{thm:clm-schur}
    For $1<p<\infty$, there exists a constant $K_p$ such that, for every symbol $m:\mathbb{Z}^2\to\mathbb{C}$ satisfying the Marcinkiewicz condition,
    \begin{equation*}
        \norm{M_m A}{S_p}
        \le K_p V(m)\norm{A}{S_p},\qquad A\in S_p.
    \end{equation*}
\end{theorem}
Chuah et al.~\cite{clm2025} showed that~\eqref{eq:meitao thm1.1} holds with $K_p\lesssim (p^*)^3$. On the other hand, restricting~\eqref{eq:meitao thm1.1} to Toeplitz symbols and applying Fourier--Schur transference~\cite[Theorem~2.1]{nr2011}, we see that
\begin{equation*}
    K_p\gtrsim B_p\approx (p^*)^{3/2}.
\end{equation*}
Our main theorem shows that this lower bound is sharp, thereby answering the question raised by Chuah et al.~\cite[Remark~5.4]{clm2025}.

We shall prove a more general result for matrices with operator-valued entries. Let $\M$ be a von Neumann algebra equipped with a normal faithful finite trace $\tau$, and equip
\begin{equation*}
    \A=B(\ell_2(\mathbb{Z}))\bar{\otimes}\M
\end{equation*}
with the trace $\operatorname{Tr}\otimes\tau$, where $\operatorname{Tr}$ is ordinary matrix trace.
\begin{theorem}\label{thm:main thm}
    Let $1<p<\infty$ and let $m:\mathbb{Z}^2\to\mathbb{C}$ satisfy the Marcinkiewicz condition \eqref{eq:marcinkiewicz condition}. Then, $M_m$ extends to a bounded operator on $L_p(\A)$ satisfying
    \begin{equation*}
        \norm{M_m A}{L_p(\A)}
        \le C(p^*)^{3/2}V(m)\norm{A}{L_p(\A)},
        \qquad A\in L_p(\A),
    \end{equation*}
    where $p^*=\max\left\{p,p/(p-1)\right\}$ and $C$ is independent of $p$, $m$ and $\M$.
\end{theorem}

Taking $\M=\mathbb{C}$ in Theorem~\ref{thm:main thm} and using the preceding lower bound, we immediately obtain the following corollary.
\begin{corollary}\label{cor:sharp schur multiplier}
    For $1<p<\infty$, there exists a absolute constant $C$ such that, for every symbol $m:\mathbb{Z}^2\to\mathbb{C}$ satisfying the Marcinkiewicz condition,
    \begin{equation}\label{eq:meitao thm1.1}
        \norm{M_m A}{S_p}
        \le C(p^*)^{3/2} V(m)\norm{A}{S_p},\qquad A\in S_p.
    \end{equation}
\end{corollary}
Corollary~\ref{cor:sharp schur multiplier} shows that Schur multiplier of Marcinkiewicz type have the same order with classic Fourier multiplier of Marcinkiewicz type. Our proof of Theorem~\ref{thm:main thm} follows Bourgain's martingale approach to the classical Littlewood--Paley inequality~\cite{bourgain1989}. The key ingredient is a sharp \emph{noncommutative dyadic Burkholder--Gundy inequality}, which we establish in Section~\ref{sec:section3}. For general noncommutative $L_p$-martingales $f=(f_n)_{n=0}^N$ with $f_0=0$, Junge and Xu~\cite[Theorem~8(ii)]{jx2005} showed that the Burkholder--Gundy inequality
\begin{equation*}
    \norm{f_N}{L_p(\M)}
    \le \beta_p\max\{\norm{S_c(f)}{L_p(\M)},\norm{S_r(f)}{L_p(\M)}\}
\end{equation*}
holds with $\beta_p\lesssim p$ as $p\to\infty$ and this order is optimal. Here $S_c(f)$ and $S_r(f)$ denote the column and row square functions of the martingale differences, respectively. For operator-valued dyadic martingales, we show that the optimal order is $\sqrt{p}$, as in the classical dyadic setting~\cite{wang1991symmetric}. This improvement is crucial for obtaining the sharp bound in~\eqref{eq:meitao thm1.1}.

To apply the dyadic Burkholder--Gundy inequality to Schur multipliers, we first shift the dyadic grid on $\mathbb{Z}$ by an integer-valued random variable $a$. For each value of \(a\), we construct a matrix martingale associated with the shifted grid. We represent the off-diagonal part of $M_m A$ by summing the shifted martingale differences and taking the expectation with respect to $a$. We then transform each matrix martingale into an operator-valued dyadic martingale by unitary conjugation. This allows us to apply the dyadic Burkholder--Gundy inequality and preserves the relevant norms. As in Bourgain's argument~\cite{bourgain1989}, the dyadic Burkholder--Gundy inequality yields a factor of $\sqrt{p}$, while the Marcinkiewicz condition and the boundedness of the triangular projection provide the remaining factor of $p$. Thus, the off-diagonal part of $M_m$ has norm at most $Cp^{3/2}V(m)$ on $L_p(\A)$. Since the diagonal projection is contractive, the diagonal part has norm at most $V(m)$. Combining these two estimates gives $K_p\lesssim p^{3/2}$ for $2\le p<\infty$. The case $1<p<2$ follows by duality.

The remainder of this paper is organized as follows. In Section~\ref{sec:prelim}, we recall some basic facts about noncommutative $L_p$-spaces, martingales and Schur multipliers. In Section~\ref{sec:section3}, we prove a sharp noncommutative dyadic Burkholder--Gundy inequality. Section~\ref{sec:sec4} is devoted to the proof of Theorem~\ref{thm:main thm} and its applications to the Marcinkiewicz and Littlewood--Paley inequalities for operator-valued functions on the $\mathbb{T}$.

Throughout the paper, $C$ denotes a positive absolute constant that may vary from line to line. We write $A\lesssim B$ if $A\le CB$, and $A\approx B$ if $A\lesssim B$ and $B\lesssim A$. For $1<p<\infty$, we denote by $q$ the conjugate exponent of $p$ and put $p^*=\max\{p,q\}$. We write $\mathbb{Z}$ for the set of integers and $\mathbb{N}_+$ for the set of positive integers, and put $\mathbb{N}=\mathbb{N}_+\cup\{0\}$. Unless otherwise stated, $(\M,\tau)$ denotes a von Neumann algebra equipped with a normal faithful finite trace $\tau$. Given a filtration $(\M_n)_{n\ge0}$ of $\M$, we write $\E_n$ for the trace-preserving conditional expectation from $\M$ onto $\M_n$. For operator-valued functions on a probability space $\Omega$, we use the algebra $\N=L_\infty(\Omega)\bar{\otimes}\M$ with the trace $\varphi=\int_\Omega\otimes\tau$ (see Example~\ref{ex1}). When $\Omega=[0,1]$, we write $\mathcal{D}_n$ for the family of dyadic subintervals of length $2^{-n}$. We use the corresponding dyadic filtration $(\N_n)_{n\ge0}$ and conditional expectations $\E_n=\mathbb{E}_n\otimes\mathrm{id}_{\M}$ as in Example~\ref{ex2}. In the matrix setting, $\A=B(\ell_2(\mathbb{Z}))\bar{\otimes}\M$ carries the semifinite trace $\operatorname{Tr}\otimes\tau$. For a fixed dyadic grid on $\mathbb{Z}$, we write $\mathscr{D}_n$ for the family of dyadic intervals of length $2^n$. The associated dyadic matrix filtration $(\A_n)_{n\ge0}$ and conditional expectations $\mathscr{E}_n$ are defined in Section~\ref{subsec:dyadic matrix filtration} and illustrated in Example~\ref{ex:dyadic matrix filtration} for $\mathbb{M}_8$.

\section{Preliminaries}\label{sec:prelim}

\subsection{Noncommutative Lebesgue spaces}\label{subsec:nc lp space}
Let $\mathcal{H}$ be a Hilbert space and $\mathcal{M}\subset B(\mathcal{H})$ a von Neumann algebra equipped with a normal faithful finite trace $\tau$. For $0<p<\infty$ and $x\in\mathcal{M}$, put
\begin{equation*}
    \|x\|_{L_p(\mathcal{M})}=\big(\tau(|x|^p)\big)^{\frac{1}{p}},
\end{equation*}
where $|x|=(x^*x)^{\frac{1}{2}}$ denotes the operator modulus. This defines a norm for $1\le p<\infty$ and a quasi-norm for $0<p<1$. The noncommutative Lebesgue spaces are given by
\begin{equation*}
    L_p(\mathcal{M},\tau)\coloneqq\overline{\mathcal{M}}^{\|\cdot\|_{L_p(\M)}},
    \qquad 0<p<\infty,
\end{equation*}
and we set $L_\infty(\mathcal{M},\tau)\coloneqq\mathcal{M}$. Let $L_0(\mathcal{M})$ denote the algebra of all $\tau$-measurable operators affiliated with $\mathcal{M}$. When no confusion arises, we abbreviate $L_p(\mathcal{M},\tau)$ simply as $L_p(\mathcal{M})$ for $0<p\leq\infty$.

For $x\in L_0(\mathcal{M})$ and $t>0$, define the distribution function by
\begin{equation*}
    \lambda_t(x)=\tau\left(\chiup_{(t,\infty)}(|x|)\right).
\end{equation*}
If $0<p<\infty$ and $x\in L_p(\mathcal{M})$, then
\begin{equation*}
    \|x\|_{L_p(\mathcal{M})}^p=p\int_0^\infty t^{p-1}\lambda_t(x)\,dt.
\end{equation*}

For self-adjoint $x,y\in L_0(\M)$ and $s,t\ge0$, the generalized singular-value inequalities (see~\cite{fk1986} and~\cite[Lemma~2.1]{jrwz2020}) give
\begin{equation}\label{eq:distribution-property}
    \lambda_{s+t}(x+y)\le\lambda_s(x)+\lambda_t(y).
\end{equation}
For self-adjoint operators $x\le y$, the spectral distribution functions satisfy (cf.~\cite[Section~2.1(c)]{hk2010})
\begin{equation}\label{eq:distribution-monotone}
    \tau\left(\chiup_{(t,\infty)}(x)\right)
    \le \tau\left(\chiup_{(t,\infty)}(y)\right).
\end{equation}
Finally, let $x,y\in L_0(\M)$ be self-adjoint and let $e\in\M$ be a projection such that $exe=eye$. Then
\begin{equation}\label{eq:distribution-compression}
    \lambda_t(x)\le\lambda_t(y)+2\tau(1-e),\qquad t\ge0.
\end{equation}
Indeed, set $z=x-y$ and let $ze=v|ze|$ be the polar decomposition of $ze$. Since $ze=(1-e)ze$, we have $vv^*\le1-e$ and $v^*v\le e$. Moreover, $z(e-v^*v)=0$. Hence
\begin{equation*}
    \lambda_0(z)\le\tau(1-e+v^*v)
    =\tau(1-e)+\tau(vv^*)\le2\tau(1-e).
\end{equation*}
Applying \eqref{eq:distribution-property} to $x=y+z$ gives \eqref{eq:distribution-compression}.

\begin{example}[The semicommutative case]\label{ex1}
    Let $(\Omega,\mathcal{F},\mu)$ be a semifinite measure space and set $\mathcal{N}=L_\infty(\Omega)\bar{\otimes}\mathcal{M}$. The product trace $\varphi=\int_\Omega\otimes\tau$ on $\mathcal{N}$ is normal, faithful and finite. For $f\in\mathcal{N}$, we have
    \begin{equation*}
        \varphi(f)=\int_\Omega\tau(f(\omega))\,d\mu(\omega)
    \end{equation*}
    and, for $0<p<\infty$,
    \begin{equation*}
        \|f\|_{L_p(\mathcal{N})}^p=\varphi(|f|^p)
        =\int_\Omega\tau(|f(\omega)|^p)\,d\mu(\omega)
        =\int_\Omega\|f(\omega)\|_{L_p(\mathcal{M})}^p\,d\mu(\omega).
    \end{equation*}
    This identity yields the isometric isomorphism $L_p(\mathcal{N})\cong L_p(\Omega;L_p(\mathcal{M}))$. For further background on noncommutative Lebesgue spaces, we refer the reader to~\cite{mp2009,px2003}.
\end{example}
\subsection{Noncommutative vector-valued \texorpdfstring{$L_p$}{Lp}-spaces}\label{subsec:vector-valued-lp}
Following Pisier and Xu~\cite{px1997}, we recall some basic facts about noncommutative vector-valued $L_p$-spaces (see also~\cite{jmp2014,mr2017,p1998}). Let $1\le p<\infty$ and let $x=(x_n)_{n\ge0}$ be a finitely supported sequence in $L_p(\M)$. Define the column and row square functions by
\begin{equation}\label{eq:square function}
    S_c(x)=\left(\sum_{n\ge0}x_n^*x_n\right)^{1/2}
    \quad\mbox{and}\quad
    S_r(x)=\left(\sum_{n\ge0}x_nx_n^*\right)^{1/2}.
\end{equation}
The corresponding column and row norms are given by
\begin{equation*}
    \norm{x}{L_p(\M;\ell_2^c)}=\norm{S_c(x)}{L_p(\M)}
    \quad\mbox{and}\quad
    \norm{x}{L_p(\M;\ell_2^r)}=\norm{S_r(x)}{L_p(\M)}.
\end{equation*}
The completions of the space of finitely supported sequences with respect to these norms are denoted by $L_p(\M;\ell_2^c)$ and $L_p(\M;\ell_2^r)$, respectively.

Let $(e_{ij})_{i,j=1}^n$ be the matrix units of $\mathbb{M}_n$. We equip $\mathbb{M}_n\bar{\otimes}\M$ with the trace $\operatorname{Tr}\otimes\tau$, where $\operatorname{Tr}(e_{ii})=1$. Then, for any $x_1,\ldots,x_n\in L_p(\M)$, we have
\begin{equation*}
    \begin{aligned}
        \norm{(x_k)_{k=1}^n}{L_p(\M;\ell_2^c)}
        &=\norm{\sum_{k=1}^n e_{k1}\otimes x_k}{L_p(\mathbb{M}_n\bar{\otimes}\M)}\quad\mbox{and}\quad
        \norm{(x_k)_{k=1}^n}{L_p(\M;\ell_2^r)}
        =\norm{\sum_{k=1}^n e_{1k}\otimes x_k}{L_p(\mathbb{M}_n\bar{\otimes}\M)}.
    \end{aligned}
\end{equation*}

For $1\le p<\infty$, we define
\begin{equation*}
    L_p(\M;\ell_2^{cr})=
    \begin{cases}
        L_p(\M;\ell_2^c)+L_p(\M;\ell_2^r), & 1\le p<2,\\[2mm]
        L_p(\M;\ell_2^c)\cap L_p(\M;\ell_2^r), & 2\le p<\infty,
    \end{cases}
\end{equation*}
equipped with the norm
\begin{equation*}
    \norm{x}{L_p(\M;\ell_2^{cr})}=
    \begin{cases}
        \displaystyle\inf_{x=y+z}\left\{\norm{y}{L_p(\M;\ell_2^c)}
        +\norm{z}{L_p(\M;\ell_2^r)}\right\}, & 1\le p<2,\\[3mm]
        \displaystyle\max\left\{\norm{x}{L_p(\M;\ell_2^c)},
        \norm{x}{L_p(\M;\ell_2^r)}\right\}, & 2\le p<\infty.
    \end{cases}
\end{equation*}
Here the infimum runs over all decompositions $x=y+z$ with $y\in L_p(\M;\ell_2^c)$ and $z\in L_p(\M;\ell_2^r)$. For $p=2$, the column and row norms coincide, and both formulas give the same norm. We use the same notation for families indexed by any countable set.

Let $1<p<\infty$ and $q=p/(p-1)$. Under the duality pairing
\begin{equation*}
    \langle x,y\rangle=\sum_{n\ge0}\tau(y_n^*x_n),
\end{equation*}
we have the isometric identifications
\begin{equation*}
    \big(L_p(\M;\ell_2^\star)\big)^*=L_q(\M;\ell_2^\star),
    \qquad \forall \star\in\{c,r,cr\}.
\end{equation*}
\begin{example}[Operator-valued Littlewood--Paley square functions]\label{exam:operator valued littlewood paley inequality}
    Let $\mathbb{T}=\mathbb{R}/\mathbb{Z}$ be equipped with normalized Haar measure and let $\N=L_\infty(\mathbb{T})\bar{\otimes}\M$ be as in Example~\ref{ex1}. For the dyadic intervals in~\eqref{eq:littlewood paley theory}, write $I_0=\{0\}$ and
    \begin{equation*}
        I_k^+=[2^{k-1},2^k)\cap\mathbb{Z}
        \qquad\mbox{and}\qquad I_k^-=-I_k^+,\quad k\ge1.
    \end{equation*}
    Thus $\mathcal{I}=\{I_0\}\cup\{I_k^+,I_k^-:k\ge1\}$. For a related dyadic decomposition on the real line, see Mei and Parcet~\cite[Section~2.4]{mp2009}.

    Let $1<p<\infty$ and let $f$ be a trigonometric polynomial with coefficients in $L_p(\M)$. The Fourier coefficients of $f$ are given by
    \begin{equation*}
        \hat{f}(k)=\int_{\mathbb{T}}f(t)e^{-2\pi ikt}\,dt\in L_p(\M),\qquad k\in\mathbb{Z}.
    \end{equation*}
    For each $I\in\mathcal{I}$, define the operator valued Littlewood--Paley projection $\mathcal{P}_I$ by
    \begin{equation*}
        (\mathcal{P}_I f)(t)=\sum_{k\in I}\hat{f}(k)e^{2\pi ikt}.
    \end{equation*}
    The associated column and row Littlewood--Paley square functions are given by
    \begin{equation*}
        \left(\sum_{I\in\mathcal{I}}|\mathcal{P}_I f|^2\right)^{1/2}
        \quad\mbox{and}\quad
        \left(\sum_{I\in\mathcal{I}}|(\mathcal{P}_I f)^*|^2\right)^{1/2},
    \end{equation*}
    respectively. In Corollary~\ref{cor:sharp constant of littlewood-paley inequality}, we determine the optimal order of the norm of the mapping
    \begin{equation*}
        f\longmapsto(\mathcal{P}_I f)_{I\in\mathcal{I}}
    \end{equation*}
    from $L_p(\N)$ into $L_p(\N;\ell_2^{cr})$.
\end{example}
\subsection{Noncommutative martingales}
Let $(\M,\tau)$ be as in Section~\ref{subsec:nc lp space} and let $\mathcal{B}$ be a von Neumann subalgebra of $\M$ containing the identity. Since $\tau$ is finite, there exists a unique trace-preserving conditional expectation $\E:\M\to\mathcal{B}$. It has the following properties.
\begin{enumerate}[(1)]
    \item $\E$ is a normal contractive positive projection from $\M$ onto $\mathcal{B}$.
    \item $\E(axb)=a\E(x)b$ for all $x\in\M$ and $a,b\in\mathcal{B}$.
    \item $\tau\circ\E=\tau$.
\end{enumerate}
For $1\le p<\infty$, $\E$ extends to a contraction from $L_p(\M)$ onto $L_p(\mathcal{B})$, still denoted by $\E$.

An increasing sequence $(\M_n)_{n\ge0}$ of unital von Neumann subalgebras of $\M$ is called a filtration if $\bigcup_{n\ge0}\M_n$ is $w^*$-dense in $\M$. Write $\E_n$ for the trace-preserving conditional expectation onto $\M_n$. A sequence $x=(x_n)_{n\ge0}$ with $x_n\in L_1(\M_n)$ is a martingale relative to this filtration if $\E_n(x_{n+1})=x_n$ for all $n\ge0$. For $1\le p\le\infty$, we call $x$ an $L_p(\M)$-martingale if $x_n\in L_p(\M_n)$ for all $n\ge0$. We say that $x$ is bounded in $L_p(\M)$ if
\begin{equation*}
    \|x\|_{L_p(\M)}=\sup_{n\ge0}\|x_n\|_{L_p(\M)}<\infty.
\end{equation*}
The martingale differences of $x$ are given by
\begin{equation*}
    d_nx=x_n-x_{n-1},\qquad n\ge1.
\end{equation*}
For a martingale $x=(x_n)_{n=0}^N$, we write $S_c(x)$ and $S_r(x)$ for the column and row square functions obtained by applying \eqref{eq:square function} to $(d_nx)_{n=1}^N$. If $x$ is self-adjoint, we write
\begin{equation*}
    S_n(x)=\left(\sum_{k=1}^n(d_kx)^2\right)^{1/2},\qquad 1\le n\le N.
\end{equation*}

\begin{example}[Operator-valued dyadic martingales]\label{ex2}
    Equip $[0,1]$ with Lebesgue measure. For $n\ge0$, put
    \begin{equation*}
        \mathcal{D}_n=\left\{[j2^{-n},(j+1)2^{-n}):0\le j<2^n\right\}
        \quad\mbox{and}\quad \mathcal{F}_n=\sigma(\mathcal{D}_n).
    \end{equation*}
    For $f\in L_1([0,1])$, the conditional expectation $\mathbb{E}_n$ with respect to $\mathcal{F}_n$ is given by
    \begin{equation*}
        \mathbb{E}_n(f)=\sum_{I\in\mathcal{D}_n} f_I\chi_I,
        \qquad \mbox{where}\ f_I=\frac{1}{|I|}\int_I f(t)\,dt.
    \end{equation*}
    As in Example~\ref{ex1}, set $\N=L_\infty([0,1])\bar{\otimes}\M$ with the trace $\varphi=\int\otimes\tau$. The von Neumann subalgebras $\N_n=L_\infty([0,1],\mathcal{F}_n)\bar{\otimes}\M$, $n\ge0$, form a filtration of $\N$. The corresponding conditional expectations are given by $\E_n=\mathbb{E}_n\otimes\mathrm{id}_{\M}$.

    For $n\ge1$, define the $n$-th Rademacher function by
    \begin{equation*}
        r_n=\sum_{I\in\mathcal{D}_{n-1}}
        \left(\chi_{I_-}-\chi_{I_+}\right),
    \end{equation*}
    where $I_-$ and $I_+$ denote the left and right children of $I$, respectively. Let $f=(f_n)_{n=0}^N$ be an $L_p(\N)$-martingale relative to filtration $(\N_n)_{n=0}^N$ with $f_0=0$. For $1\le n\le N$ and $I\in\mathcal{D}_{n-1}$, $d_nf$ is constant on each child of $I$. Since the two children have equal measure and $\E_{n-1}(d_nf)=0$, the corresponding values are negatives of each other. Thus
    \begin{equation*}
        d_nf=r_na_n,\qquad a_n\in L_p(\N_{n-1}).
    \end{equation*}
    If $f$ is self-adjoint, then $(d_nf)^2=a_n^2$, so that
    \begin{equation*}
        S_n(f)^2=\sum_{k=1}^n a_k^2
    \end{equation*}
    is $\N_{n-1}$-measurable for every $1\le n\le N$. It follows that the sequence $(S_n(f))_{n=1}^N$ is predictable. For this example, see also~\cite[Appendix~B.3(b)]{mp2009}.
\end{example}
We shall use the following Golden--Thompson inequality in Section~\ref{sec:section3}.
\begin{lemma}[{\rm\cite[Theorem~4]{ruskai1972} or \cite[Theorem~A]{narcisse2024}}]\label{lem:golden-thompson}
    Let $x,y\in\M$ be self-adjoint. Then, we have
    \begin{equation*}
        \tau(e^{x+y})\le\tau(e^x e^y).
    \end{equation*}
\end{lemma}
\subsection{Matrix algebras and dyadic matrix filtrations}\label{subsec:dyadic matrix filtration}
We now describe the dyadic matrix filtration on $\A$ used in Section~\ref{sec:sec4}. For background on the material in this subsection, see~\cite{gppw2026,jlmx2006}.
Recall that $\A=B(\ell_2(\mathbb{Z}))\bar{\otimes}\M$ is equipped with the normal faithful semifinite trace $\operatorname{Tr}\otimes\tau$. Let $(E_{ij})_{i,j\in\mathbb{Z}}$ be the standard matrix units of $B(\ell_2(\mathbb{Z}))$, so that $\operatorname{Tr}(E_{ii})=1$ for all $i\in\mathbb{Z}$.

Let $1\le p<\infty$ and let $A=(A_{ij})_{i,j\in\mathbb{Z}}$ be a finitely supported matrix with entries in $L_p(\M)$. We identify $A$ with the element
\begin{equation*}
    A=\sum_{i,j\in\mathbb{Z}}E_{ij}\otimes A_{ij}\in L_p(\A).
\end{equation*}
Its norm is given by
\begin{equation*}
    \norm{A}{L_p(\A)}=\left((\operatorname{Tr}\otimes\tau)\big((A^*A)^{p/2}\big)\right)^{1/p}.
\end{equation*}
If $A$ is supported in $J\times J$ for a finite interval $J\subset\mathbb{Z}$, then
\begin{equation*}
    \norm{A}{L_p(\A)}
    =\norm{A}{L_p(B(\ell_2(J))\bar{\otimes}\M,\operatorname{Tr}\otimes\tau)}.
\end{equation*}
The completion of the space of finitely supported matrices in this norm is $L_p(\A)$. When $\M=\mathbb{C}$ and $\tau(1)=1$, $L_p(\A)$ coincides isometrically with the Schatten class $S_p=S_p(\ell_2(\mathbb{Z}))$. We regard finite rectangular matrices with entries in $L_p(\M)$ as elements of $L_p(\A)$ by extending them by zero.

Fix $a\in\mathbb{Z}$ and let $J=[a,a+2^L)\cap\mathbb{Z}$. Identify $B(\ell_2(J))$ with $\mathbb{M}_{2^L}$. For $0\le n\le L$, put
\begin{equation*}
    \mathscr{D}_n=\left\{
    [a+k2^n,a+(k+1)2^n)\cap\mathbb{Z}:
    k=0,\ldots,2^{L-n}-1
    \right\}.
\end{equation*}
The corresponding block-diagonal subalgebras
\begin{equation*}
    \mathscr{m}_n(\mathbb{M}_{2^L})=\bigoplus_{j=1}^{2^{L-n}}\mathbb{M}_{2^n},
    \qquad 0\le n\le L,
\end{equation*}
form a filtration of $\mathbb{M}_{2^L}$.

For any finite interval $I\subset\mathbb{Z}$, put $P_I=\sum_{i\in I}E_{ii}\otimes 1_{\M}$. The trace-preserving conditional expectation from $\mathbb{M}_{2^L}\bar{\otimes}\M$ onto $\mathscr{m}_n(\mathbb{M}_{2^L})\bar{\otimes}\M$ is given by
\begin{equation*}
    \mathscr{E}_n(A)=\sum_{I\in\mathscr{D}_n}P_IAP_I.
\end{equation*}
Thus $\mathscr{E}_n$ retains the diagonal blocks of size $2^n\times 2^n$ and sets all other entries equal to zero. In particular, $\mathscr{E}_0(A)$ is the diagonal part of $A$ and $\mathscr{E}_L(A)=A$. For each $A\in L_p(\mathbb{M}_{2^L}\bar{\otimes}\M)$, the sequence $(\mathscr{E}_n(A))_{n=0}^L$ is an $L_p(\A)$-martingale.

\begin{example}\label{ex:dyadic matrix filtration}
    For $\M=\mathbb{C}$ and $L=3$, the dyadic filtration of $\mathbb{M}_8$ is given by
    \begin{equation*}
        \mathscr{m}_n(\mathbb{M}_8)=\bigoplus_{j=1}^{2^{3-n}}\mathbb{M}_{2^n},
        \qquad 0\le n\le3.
    \end{equation*}
    Each $*$ below represents an arbitrary complex entry retained by $\mathscr{E}_n$.
    \setlength{\arraycolsep}{3.5pt}
    \begin{equation*}
        \mathscr{m}_0(\mathbb{M}_8)=\left\{\begin{pmatrix}
            *&0&0&0&0&0&0&0\\
            0&*&0&0&0&0&0&0\\
            0&0&*&0&0&0&0&0\\
            0&0&0&*&0&0&0&0\\
            0&0&0&0&*&0&0&0\\
            0&0&0&0&0&*&0&0\\
            0&0&0&0&0&0&*&0\\
            0&0&0&0&0&0&0&*
        \end{pmatrix}\right\},\qquad
        \mathscr{m}_1(\mathbb{M}_8)=\left\{\begin{pmatrix}
            *&*&0&0&0&0&0&0\\
            *&*&0&0&0&0&0&0\\
            0&0&*&*&0&0&0&0\\
            0&0&*&*&0&0&0&0\\
            0&0&0&0&*&*&0&0\\
            0&0&0&0&*&*&0&0\\
            0&0&0&0&0&0&*&*\\
            0&0&0&0&0&0&*&*
        \end{pmatrix}\right\},
    \end{equation*}
    \begin{equation*}
        \mathscr{m}_2(\mathbb{M}_8)=\left\{\begin{pmatrix}
            *&*&*&*&0&0&0&0\\
            *&*&*&*&0&0&0&0\\
            *&*&*&*&0&0&0&0\\
            *&*&*&*&0&0&0&0\\
            0&0&0&0&*&*&*&*\\
            0&0&0&0&*&*&*&*\\
            0&0&0&0&*&*&*&*\\
            0&0&0&0&*&*&*&*
        \end{pmatrix}\right\},\qquad
        \mathscr{m}_3(\mathbb{M}_8)=\left\{\begin{pmatrix}
            *&*&*&*&*&*&*&*\\
            *&*&*&*&*&*&*&*\\
            *&*&*&*&*&*&*&*\\
            *&*&*&*&*&*&*&*\\
            *&*&*&*&*&*&*&*\\
            *&*&*&*&*&*&*&*\\
            *&*&*&*&*&*&*&*\\
            *&*&*&*&*&*&*&*
        \end{pmatrix}\right\}.
    \end{equation*}
\end{example}

Returning to $\A$, we extend $\mathscr{D}_n$ to $\mathbb{Z}$ by allowing $k$ to range over all integers. Let $\A_n$ be the von Neumann subalgebra of $\A$ consisting of block-diagonal matrices with respect to $\mathscr{D}_n$. Setting $\A_n=\A$ for $n>L$, we obtain a filtration of $\A$. For $0\le n\le L$, the trace-preserving conditional expectation from $\A$ onto $\A_n$ is given by
\begin{equation*}
    \mathscr{E}_n(A)=\sum_{I\in\mathscr{D}_n}P_IAP_I.
\end{equation*}
For $A\in\A$, the series converges in the strong operator topology. Each finite partial sum is a compression followed by a conditional expectation and is therefore contractive on $L_p(\A)$. By density of finitely supported matrices, the same formula holds for $A\in L_p(\A)$, $1\le p<\infty$, with convergence in $L_p(\A)$.

For $1\le n\le L$ and $I\in\mathscr{D}_n$, let $I_-$ and $I_+$ denote the left and right halves of $I$, respectively. Since $P_I=P_{I_-}+P_{I_+}$, we have
\begin{equation}\label{eq:martingale difference decompsition}
    \begin{aligned}
        d_n(A)&=\mathscr{E}_n(A)-\mathscr{E}_{n-1}(A)=\sum_{I\in\mathscr{D}_n}
        \left(P_{I_-}AP_{I_+}+P_{I_+}AP_{I_-}\right).
    \end{aligned}
\end{equation}
Thus $d_n$ retains precisely those entries $A_{ij}$ for which $i$ and $j$ lie in opposite subinterval of the same interval in $\mathscr{D}_n$.
In particular, $(d_n(A))_{ij}=\chi_n(i,j)A_{ij}$, where
\begin{equation*}
    \chi_n(i,j)=\sum_{I\in\mathscr{D}_n}
    \left(\mathbf{1}_{I_-}(i)\mathbf{1}_{I_+}(j)
    +\mathbf{1}_{I_+}(i)\mathbf{1}_{I_-}(j)\right),
    \qquad i,j\in\mathbb{Z}.
\end{equation*}
Writing $M_{\chi_n}$ for entrywise multiplication by $\chi_n$, we have $d_n(A)=M_{\chi_n}(A)$. Since $\mathscr{E}_n d_n=d_n$ and $\mathscr{E}_{n-1}d_n=0$, it follows that
\begin{equation*}
    M_{\chi_n}(A)=A
    \quad\Longleftrightarrow\quad
    \mathscr{E}_n(A)=A\quad\text{and}\quad\mathscr{E}_{n-1}(A)=0.
\end{equation*}
Consequently, a matrix $A\in L_p(\A)$ is a martingale difference at level $n$ if and only if $M_{\chi_n}(A)=A$.

\subsection{Toeplitz symbols and Fourier--Schur transference}\label{subsec:schur transference}
With the notation of Example~\ref{exam:operator valued littlewood paley inequality}, we have $J_k=I_k^+\cup I_k^-$ for $k\ge1$. We call $M_m$ (see \eqref{eq:schur multiplier}) a \emph{Schur multiplier of Marcinkiewicz type} if $V(m)<\infty$, where $V(m)$ is defined in~\eqref{eq:marcinkiewicz condition}.

For a Toeplitz symbol $m(i,j)=\lambda_{i-j}$, we have
\begin{equation}\label{eq:toeplitz variation}
    V(m)\approx V(\lambda),
\end{equation}
where $V(\lambda)$ is defined just before~\eqref{eq:marcinkiewicz thm}. Indeed,
\begin{equation*}
    V(\lambda)=\norm{\lambda}{\ell_\infty(\mathbb{Z})}+V_1(m),
\end{equation*}
and since $-J_k=J_k$,
\begin{equation*}
    V_2(m)=\sup_{k\ge1}\sum_{n\in J_k}|\lambda_{-n-1}-\lambda_{-n}|
    =\sup_{k\ge1}\sum_{n\in J_k-1}|\lambda_{n+1}-\lambda_n|
    \le V_1(m)+4\norm{\lambda}{\ell_\infty(\mathbb{Z})}.
\end{equation*}
The inequality holds since $(J_k-1)\setminus J_k$ contains at most two integers. This proves~\eqref{eq:toeplitz variation}.

Let $\N$ be as in Example~\ref{exam:operator valued littlewood paley inequality}. For $1\le p<\infty$, we use the same notation $T_\lambda$ as in~\eqref{eq:marcinkiewicz thm} for the Fourier multiplier acting on trigonometric polynomials with coefficients in $L_p(\M)$. We recall the Fourier--Schur transference principle of Neuwirth and Ricard~\cite[Theorem~2.7(b)]{nr2011} for $\mathbb{Z}$ (see also~\cite[(FS)]{cgpt2023}). Here $\|\cdot\|_{\mathrm{cb}}$ denotes the completely bounded norm (see \cite{p1998}).

\begin{lemma}
    Let $1< p<\infty$ and let $\lambda\in\ell_\infty(\mathbb{Z})$. For $m(i,j)=\lambda_{i-j}$, we have
    \begin{equation*}
        \norm{M_m\colon S_p\to S_p}{\mathrm{cb}}
        =\norm{T_\lambda\colon L_p(\mathbb{T})\to L_p(\mathbb{T})}{\mathrm{cb}}.
    \end{equation*}
\end{lemma}

For the operator-valued estimates in Section~\ref{sec:sec4}, we shall also need the following norm limits. For each trigonometric polynomial $f$ with coefficients in $L_p(\M)$, let $T_N(f)$ denote the $N\times N$ Toeplitz matrix $(\hat{f}(i-j))_{1\le i,j\le N}$. If $m(i,j)=\lambda_{i-j}$, then
\begin{equation*}
    T_N(T_\lambda f)=\left(\lambda_{i-j}\hat{f}(i-j)\right)_{1\le i,j\le N}=M_m(T_N(f)).
\end{equation*}

\begin{lemma}\label{lem:transference}
    Let $1\le p<\infty$ and let $f$ be a trigonometric polynomial in $L_p(\N)$. Then
    \begin{equation*}
        \lim_{N\to\infty}
        N^{-1/p}\|T_N(f)\|_{L_p(\A)}
        =\|f\|_{L_p(\N)}.
    \end{equation*}
    Moreover, for $2\le p<\infty$ and any finite family $f_1,\ldots,f_l$ of such polynomials, we have
    \begin{equation*}
        \begin{aligned}
            \lim_{N\to\infty}N^{-1/p}
            \|(T_N(f_k))_{k=1}^l\|_{L_p(\mathcal{A};\ell_2^{cr})}=\|(f_k)_{k=1}^l\|_{L_p(\mathcal{N};\ell_2^{cr})}.
        \end{aligned}
    \end{equation*}
\end{lemma}
\begin{proof}
    Suppose that $f(t)=\sum_{n=-d}^d\hat{f}(n)e^{2\pi int}$ and $N>2d$. Let $C_N\in\mathbb{C}^{N\times N}$ be the cyclic shift matrix given by $C_Ne_j=e_{j+1}$, where $e_{N+1}=e_1$. Set
    \begin{equation*}
        \mathscr{C}_N(f)=\sum_{n=-d}^d C_N^n\otimes\hat{f}(n).
    \end{equation*}
    Note that the unitary matrix
    \begin{equation*}
        U=\frac{1}{\sqrt{N}}
        \left(e^{-2\pi i(j-1)(k-1)/N}\right)_{1\le j,k\le N}
    \end{equation*}
    satisfies
    \begin{equation*}
        (U^*\otimes 1_{\M})\mathscr{C}_N(f)(U\otimes 1_{\M})
        =\operatorname{diag}\{f(0),f(1/N),\ldots,f((N-1)/N)\}.
    \end{equation*}
    By the continuity of $t\mapsto\norm{f(t)}{L_p(\M)}^p$, we have
    \begin{equation*}
        \begin{aligned}
            \lim_{N\to\infty}\frac{1}{N}\norm{\mathscr{C}_N(f)}{L_p(\A)}^p
            &=\lim_{N\to\infty}\frac{1}{N}\sum_{j=0}^{N-1}\norm{f(j/N)}{L_p(\M)}^p=\int_{\mathbb{T}}\norm{f(t)}{L_p(\M)}^p\,dt
            =\norm{f}{L_p(\N)}^p.
        \end{aligned}
    \end{equation*}

    For $|n|\le d$, put
    \begin{equation*}
        P_n=\sum_{\substack{1\le j\le N\\j+n\notin\{1,\ldots,N\}}}E_{jj}.
    \end{equation*}
    Then,
    \begin{equation*}
        \mathscr{C}_N(f)-T_N(f)=\sum_{n=-d}^d C_N^nP_n\otimes\hat{f}(n).
    \end{equation*}
    Since $|C_N^nP_n|=P_n$ and $\operatorname{Tr}(P_n)=|n|$, the triangle inequality gives
    \begin{equation*}
        \begin{aligned}
            N^{-1/p}\norm{\mathscr{C}_N(f)-T_N(f)}{L_p(\A)}
            &\le\sum_{n=-d}^d\left(\frac{|n|}{N}\right)^{1/p}\norm{\hat{f}(n)}{L_p(\M)}\to0
        \end{aligned}
    \end{equation*}
    as $N\to\infty$. This proves the first assertion.

    To prove the second assertion, we first consider the column norm. Let $(e_{ij})_{i,j=1}^l$ and $(E_{ij})_{i,j=1}^N$ be the matrix units of $\mathbb{M}_l$ and $\mathbb{M}_N$, respectively. Set
    \begin{equation*}
        F_c(t)=\sum_{k=1}^l e_{k1}\otimes f_k(t).
    \end{equation*}
    By the definition of $T_N$, we have
    \begin{equation*}
        T_N(F_c)=\sum_{i,j=1}^N\sum_{k=1}^l
        E_{ij}\otimes e_{k1}\otimes\hat{f}_k(i-j).
    \end{equation*}
    Let $\sigma$ denote the trace-preserving flip of the two matrix factors. Then
    \begin{equation*}
        \sigma(T_N(F_c))=\sum_{k=1}^l e_{k1}\otimes T_N(f_k).
    \end{equation*}
    We apply the first assertion to $F_c$ with $\M$ replaced by $\mathbb{M}_l\bar{\otimes}\M$. Using the matrix representation of the column norm in Section~\ref{subsec:vector-valued-lp}, we obtain
    \begin{equation*}
        \begin{aligned}
            \lim_{N\to\infty}N^{-1/p}
            \norm{(T_N(f_k))_{k=1}^l}{L_p(\A;\ell_2^c)}
            &=\lim_{N\to\infty}N^{-1/p}
            \norm{T_N(F_c)}{L_p(\mathbb{M}_N\bar{\otimes}\mathbb{M}_l\bar{\otimes}\M)}\\
            &=\norm{F_c}{L_p(L_\infty(\mathbb{T})\bar{\otimes}\mathbb{M}_l\bar{\otimes}\M)}
            =\norm{(f_k)_{k=1}^l}{L_p(\N;\ell_2^c)}.
        \end{aligned}
    \end{equation*}
    The row case follows by applying the column case to $(f_k^*)_{k=1}^l$, since $T_N(f_k^*)=T_N(f_k)^*$. Taking the maximum of the column and row norms completes the proof.
\end{proof}

In particular, if $m(i,j)=\lambda_{i-j}$ and $M_m$ is bounded on $L_p(\A)$, then
\begin{equation*}
    \begin{aligned}
        \norm{T_\lambda f}{L_p(\N)}
        &=\lim_{N\to\infty}N^{-1/p}\norm{M_m(T_N(f))}{L_p(\A)}\\
        &\le \norm{M_m}{L_p(\A)\to L_p(\A)}\norm{f}{L_p(\N)}
    \end{aligned}
\end{equation*}
for every trigonometric polynomial $f$ in $L_p(\N)$. By density, $T_\lambda$ extends to a bounded operator on $L_p(\N)$. For further results on the noncommutative $L_p$-theory of Fourier and Schur multipliers, we refer the reader to~\cite{dldls2018,gjp2017,jmp2014,jmp2018,ldls2011,mr2017,mrx2022,prdls2022,pr2016}.

\section{Sharp bounds for the noncommutative dyadic Burkholder--Gundy inequality}\label{sec:section3}
In this section, we use the dyadic filtration $(\N_n)_{n\ge0}$ on $\N=L_\infty([0,1])\bar{\otimes}\M$ introduced in Example~\ref{ex2}. We normalize $\tau$ so that $\tau(1)=1$. Then $\varphi=\int\otimes\tau$ satisfies $\varphi(1)=1$. The following estimate for operator-valued dyadic martingales supplies the factor $\sqrt{p}$ in the proof of Theorem~\ref{thm:main thm}.

\begin{theorem}\label{thm:main-thm}
    For every dyadic $L_p(\N)$-martingale $f=(f_n)_{n=0}^N$ with $f_0=0$, there is a absolute constant $C>0$ such that
    \begin{equation*}
        \norm{f_N}{L_p(\N)}
        \le C\sqrt{p}\max\{\norm{S_c(f)}{L_p(\N)},\norm{S_r(f)}{L_p(\N)}\},
    \end{equation*}
    This order $\sqrt{p}$ is optimal.
\end{theorem}

For the lower bound in Theorem~\ref{thm:main-thm}, take $N=\lceil p\rceil$ and $f_n=\sum_{j=1}^n r_j\,1$ for $0\le n\le N$, where $\{r_j\}_{j\ge0}$ is the Rademacher function sequence. Then $S_c(f)=S_r(f)=\sqrt{N}\,1$. Since all $N$ signs are positive on a set of measure $2^{-N}$, we have
\begin{equation*}
    \frac{\norm{f_N}{L_p(\N)}}{\sqrt{N}}
    \ge\sqrt{N}\,2^{-N/p}\gtrsim\sqrt{p}.
\end{equation*}

It remains to prove the upper bound. The next lemma gives a Gaussian tail estimate for self-adjoint dyadic martingales with bounded square functions.

\begin{lemma}\label{lem:nc azuma}
    Let $f=(f_n)_{n=0}^N$ be a self-adjoint dyadic $L_1(\N)$-martingale with $f_0=0$. If $S_N(f)^2\le b^2$ for some $b>0$, then
    \begin{equation*}
        \lambda_{t}(f_N)\le\frac{2t^2}{b^4}\exp\left(-\frac{t^2}{2b^2}\right)\|f_N\|_{L_2(\N)}^2,\qquad \forall t\ge2b.
    \end{equation*}
\end{lemma}
\begin{proof}
    By Example~\ref{ex2}, we can write $d_nf=r_na_n$ for some self-adjoint $a_n\in\N_{n-1}$. Averaging over the two possible values of $r_n$, we obtain, for each $\theta\in\mathbb{R}$,
    \begin{equation*}
        \E_{n-1}\left(\exp\left(\theta d_nf-\frac{\theta^2(d_nf)^2}{2}\right)\right)
        =e^{-\theta^2(d_nf)^2/2}\cosh\left(\theta d_nf\right)\le 1.
    \end{equation*}
    Here we use the inequality $\cosh(t)\le e^{t^2/2}$ for all $t\in\mathbb{R}$. Set $F_0=0$, and for each $1\le n\le N$,
    \begin{equation*}
        F_n=\pm \theta f_n-\frac{\theta^2}{2} S_n(f)^2.
    \end{equation*}
    Since $F_n=F_{n-1}\pm\theta d_nf-(\theta d_nf)^2/2$, Lemma~\ref{lem:golden-thompson} gives
    \begin{equation*}
        \begin{aligned}
            \varphi(e^{F_n})
            &\le \varphi\left(e^{F_{n-1}}e^{\pm\theta d_nf-(\theta d_nf)^2/2}\right)\\
            &=\varphi\left(e^{F_{n-1}}\E_{n-1}\left(e^{\pm\theta d_nf-(\theta d_nf)^2/2}\right)\right)
            \le \varphi(e^{F_{n-1}}).
        \end{aligned}
    \end{equation*}
    Therefore,
    \begin{equation}\label{eq:eq2}
        \varphi(e^{F_N})\le\varphi(e^{F_{N-1}})\le\cdots\le\varphi(e^{F_0})=\varphi(1)=1.
    \end{equation}
    Let $\phi(t)=e^t-t-1$ for $t\in\mathbb{R}$. Then $\phi$ is nonnegative on $\mathbb{R}$ and increasing on $[0,\infty)$. Since $\varphi(f_N)=0$, it follows from \eqref{eq:eq2} and the orthogonality of the martingale differences that
    \begin{equation*}
        \varphi(\phi(F_N))\le -\varphi(F_N)
        =\frac{\theta^2}{2}\varphi(S_N(f)^2)
        =\frac{\theta^2}{2}\norm{f_N}{L_2(\N)}^2.
    \end{equation*}
    For $t\ge2b$, take $\theta=t/b^2$ and put $u=\theta t-\theta^2b^2/2=t^2/(2b^2)$. Since $F_N\ge\pm\theta f_N-\theta^2b^2/2$, \eqref{eq:distribution-monotone} gives
    \begin{equation*}
        \varphi\left(\chiup_{(t,\infty)}(\pm f_N)\right)
        \le \varphi\left(\chiup_{(u,\infty)}(F_N)\right)
        \le \frac{\varphi(\phi(F_N))}{\phi(u)}
        \le \frac{\theta^2}{2\phi(u)}\norm{f_N}{L_2(\N)}^2.
    \end{equation*}
    Adding the estimates for the two signs and using $\phi(u)\ge e^u/2$ for $u\ge2$, we obtain the desired inequality.
\end{proof}

To apply Lemma~\ref{lem:nc azuma}, we need to construct martingales with bounded square functions. As a first step, we adapt Cuculescu's construction~\cite{cuculescu1970,narcisse2002} to the predictable sequence $(S_n(f)^2)$.

\begin{proposition}\label{prop:cuculescu}
    Let $f=(f_n)_{n=0}^N$ be a self-adjoint $L_1(\N)$-martingale with $f_0=0$. For each $a>0$, set $q_0^{(a)}=1$ and, for $1\le n\le N$, define
    \begin{equation}\label{eq:original-cuc}
        q_n^{(a)}=\chiup_{[0,a^2]}\left(q_{n-1}^{(a)}S_n(f)^2q_{n-1}^{(a)}\right).
    \end{equation}
    Then, the following assertions hold.
    \begin{enumerate}[\rm(i)]
        \item $q_n^{(a)}\in\N_{n-1}$ for every $1\le n\le N$.
        \item $q_n^{(a)}$ commutes with $q_{n-1}^{(a)}S_n(f)^2q_{n-1}^{(a)}$ for every $1\le n\le N$.
        \item $q_n^{(a)}\le q_{n-1}^{(a)}$ for every $1\le n\le N$.
        \item $q_n^{(a)}S_n(f)^2q_n^{(a)}\le a^2q_n^{(a)}$ for every $1\le n\le N$.
        \item If $4\le p<\infty$ and $f$ is an $L_p(\N)$-martingale, then
            \begin{equation*}
            p\int_0^\infty a^{p-1}\varphi(1-q_N^{(a)})\,da
            \le \frac{2^{p/2+1}}{p-2}\norm{S_N(f)}{L_p(\N)}^p.
        \end{equation*}
    \end{enumerate}
\end{proposition}
\begin{proof}
    By Example~\ref{ex2}, $S_n(f)^2$ is $\N_{n-1}$-measurable. Thus (i) follows by induction from~\eqref{eq:original-cuc}. Items (ii)--(iv) follow from the definition of the spectral projection (see also \cite[Proposition~2.3]{narcisse2002}).

    To prove (v), fix $a>0$ and set $p_n=q_{n-1}^{(a)}-q_n^{(a)}$ for $1\le n\le N$. Note that
    \begin{equation*}
        p_n=\chiup_{(a^2,\infty)}\left(q_{n-1}^{(a)}S_n(f)^2q_{n-1}^{(a)}\right)
        \quad\mbox{and}\quad p_nS_n(f)^2p_n\ge a^2p_n.
    \end{equation*}
    The projections $p_n$ are pairwise orthogonal and $\sum_{n=1}^N p_n=1-q_N^{(a)}$. Hence, we obtain
    \begin{equation*}
        \begin{aligned}
            a^2\varphi(1-q_N^{(a)})
            &\le \sum_{n=1}^N\varphi\left(p_nS_n(f)^2p_n\right)\le \sum_{n=1}^N\varphi\left(p_nS_N(f)^2p_n\right)\\
            &=\varphi\left((1-q_N^{(a)})S_N(f)^2(1-q_N^{(a)})\right)\\
            &\le \frac{a^2}{2}\varphi(1-q_N^{(a)})
            +\varphi\left(\left(S_N(f)^2-\frac{a^2}{2}1\right)_+\right).
        \end{aligned}
    \end{equation*}
    Here $t_+=\max\{t,0\}$ for $t\in\mathbb{R}$, and the last inequality follows from $S_N(f)^2\le \frac{a^2}{2}1+\left(S_N(f)^2-\frac{a^2}{2}1\right)_+$. It follows that
    \begin{equation*}
        \varphi(1-q_N^{(a)})\le \frac{2}{a^2}\varphi\left(\left(S_N(f)^2-\frac{a^2}{2}1\right)_+\right).
    \end{equation*}
    Let $\mu$ denote the spectral measure of $S_N(f)^2$. Integrating this estimate against $pa^{p-1}\,da$ and applying the Borel functional calculus and Tonelli's theorem, we obtain
    \begin{equation*}
        \begin{aligned}
            p\int_0^\infty a^{p-1}\varphi(1-q_N^{(a)})\,da
            &\le p\int_0^\infty\left(2\int_0^{\sqrt{2v}}a^{p-3}(v-a^2/2)\,da\right)
            d(\varphi\circ \mu)(v)\\
            &=\frac{2^{p/2+1}}{p-2}\varphi(S_N(f)^p)
            =\frac{2^{p/2+1}}{p-2}\norm{S_N(f)}{L_p(\N)}^p .
        \end{aligned}
    \end{equation*}
\end{proof}

We now use the projections of Proposition~\ref{prop:cuculescu} to construct a martingale whose square function is bounded and whose differences agree with those of $f$ under compression.

\begin{lemma}\label{lem:consturt a bounded spare function}
    Let $p$, $f$ and $(q_n^{(a)})_{n=0}^N$ be as in Proposition~\ref{prop:cuculescu}. For each $a>0$, there exists a self-adjoint $L_p(\N)$-martingale $g_a=\left(\E_n\left(g_{a}\right)\right)_{n=0}^N$ with initial-zero such that, for each $1\le n\le N$,
    \begin{equation}\label{eq:properties of g}
        \sum_{k=1}^{N}|d_kg_a|^2\le 4a^2\quad\mbox{and}\quad q_n^{(a)}(d_ng_a)q_n^{(a)}=q_n^{(a)}d_nfq_n^{(a)}.
    \end{equation}
\end{lemma}
\begin{proof}
    We first construct a sequence of operators $\left(Q_n\right)_{n=0}^N$ with the following properties.
    \begin{enumerate}[\rm (i)]
        \item For each $1\le n\le N$, we have $Q_n\in\N_{n-1}$, $Q_nq_n^{(a)}=q_n^{(a)}$ and $q_n^{(a)}Q_n=Q_n$.
        \item For each $1\le n\le N$, we have $V_n:=\sum_{k=1}^nQ_k^*(d_kf)^2Q_k\le2a^2$.
        \item $\sup_{0\le n\le N}\norm{Q_n}{L_\infty(\N)}\le\sqrt{2}$.
    \end{enumerate}
    Set $Q_0=1$ and $V_0=0$. Suppose that $Q_0,\ldots,Q_{n-1}$ have been chosen. Put $D_n=2a^2-V_{n-1}$. Since $(q_n^{(a)})_{n=0}^N$ decrease with $n$, the induction hypothesis (i) gives
    \begin{equation*}
        q_n^{(a)}V_{n-1}q_n^{(a)}=\sum_{k=1}^{n-1}q_n^{(a)}q_k^{(a)}Q_k^*(d_kf)^2Q_kq_k^{(a)}q_n^{(a)}=q_n^{(a)}S_{n-1}(f)^2q_{n}^{(a)},
    \end{equation*}
    and Proposition~\ref{prop:cuculescu}~(iv) gives
    \begin{equation*}
        q_n^{(a)}S_{n-1}(f)^2q_n^{(a)}+q_n^{(a)}(d_nf)^2q_n^{(a)}=q_n^{(a)}S_n(f)^2q_n^{(a)}\le a^2.
    \end{equation*}
    It follows that $q_n^{(a)}V_{n-1}q_n^{(a)}\le a^2q_n^{(a)}$, and hence
    \begin{equation}\label{eq:eq1}
        q_n^{(a)}D_nq_n^{(a)}=2a^2q_n^{(a)}-q_n^{(a)}V_{n-1}q_n^{(a)}\ge a^2q_n^{(a)}\quad\mbox{and}\quad q_n^{(a)}D_nq_n^{(a)}\ge q_n^{(a)}(d_nf)^2q_n^{(a)}.
    \end{equation}
    Set $Q_n=(q_n^{(a)}D_nq_n^{(a)})^{-1}q_n^{(a)}D_n$, where the inverse is taken in $q_n^{(a)}\N_nq_n^{(a)}$. By definition, $q_n^{(a)}Q_n=Q_n$. Since $D_n\in \N_{n-1}$, Proposition~\ref{prop:cuculescu}~(i) implies that $Q_n\in \N_{n-1}$. Moreover,
    \begin{equation*}
        Q_nq_n^{(a)}=(q_n^{(a)}D_nq_n^{(a)})^{-1}q_n^{(a)}D_n(q_n^{(a)})^2=q_n^{(a)}.
    \end{equation*}
    This proves (i). The definition of $Q_n$ gives $q_n^{(a)}D_nQ_n=q_n^{(a)}D_n$. Since $q_n^{(a)}Q_n=Q_n$, it follows that $Q_n^*D_n(1-Q_n)=0$. Using \eqref{eq:eq1} and the positivity of $D_n$, we obtain
    \begin{equation*}
        \begin{aligned}
            Q_n^*(d_nf)^2Q_n
            &=Q_n^*q_n^{(a)}(d_nf)^2q_n^{(a)}Q_n\\
            &\le Q_n^*(q_n^{(a)}D_nq_n^{(a)})Q_n=Q_n^*D_nQ_n\\
            &=D_n-(1-Q_n)^*D_n(1-Q_n)\\
            &\le D_n=2a^2-V_{n-1}.
        \end{aligned}
    \end{equation*}
    This proves (ii). Since $\phi(t)=t^2-2a^2t$ is nonpositive on $[0,2a^2]$, the functional calculus gives
    \begin{equation*}
        \phi(V_{n-1})=V_{n-1}^2-2a^2V_{n-1}\le 0.
    \end{equation*}
    Thus $D_n^2\le 2a^2D_n$. For each $1\le n\le N$, it follows from \eqref{eq:eq1} that
    \begin{equation*}
        Q_nQ_n^*\le2a^2(q_n^{(a)}D_nq_n^{(a)})^{-1}\le 2q_n^{(a)}.
    \end{equation*}
    This proves (iii).

    For $1\le n\le N$, set $d_ng_a=Q_n^*(d_nf)Q_n$. By (i), $d_ng_a$ are self-adjoint martingale differences satisfying
    \begin{equation*}
        q_n^{(a)}(d_ng_a)q_n^{(a)}=q_n^{(a)}Q^*_n(d_nf)Q_nq_n^{(a)}=q_n^{(a)}d_nfq_n^{(a)}.
    \end{equation*}
    Moreover, (ii) and (iii) yield
    \begin{equation*}
        \sum_{n=1}^{N}|d_ng_a|^2=\sum_{n=1}^NQ_n^*(d_nf)Q_nQ_n^*(d_nf)Q_n\le 2\sum_{n=1}^NQ_n^*(d_nf)^2Q_n\le 4a^2.
    \end{equation*}
\end{proof}

\begin{proof}[Proof of Theorem~\ref{thm:main-thm}]
    It suffices to prove the upper bound for $p\ge4$. We first assume that $f$ is self-adjoint. For each $a>0$, let $g_a$ be the martingale constructed in Lemma~\ref{lem:consturt a bounded spare function}. Fix $a>0$ and put $a(k)=4^{-k}a$ for $k\in\mathbb{N}$. Set $h_a=g_a-g_{\frac{a}{4}}$ and $e=q_N^{(a)}\wedge q_N^{(a/4)}$. By \eqref{eq:properties of g},
    \begin{equation*}
        \begin{aligned}
            e(d_nh_a)e&=eq_N^{(a)}(d_ng_a)q_N^{(a)}e-eq_N^{(a/4)}(d_ng_{\frac{a}{4}})q_N^{(a/4)}e\\
            &=e(d_nf)e-e(d_nf)e=0
        \end{aligned}
    \end{equation*}
    and
    \begin{equation*}
        S_N(h_a)^2\le \frac{5}{4}S_N(g_a)^2+5S_N(g_{\frac{a}{4}})^2\le \frac{25}{4}a^2.
    \end{equation*}
    Here we used $(x-y)^2\le \frac{5}{4}x^2+5y^2$ for self-adjoint operators $x$ and $y$. By orthogonality of the martingale differences and the preceding estimates,
    \begin{equation*}
        \begin{aligned}
            \norm{h_a}{L_2(\N)}^2&=\sum_{n=1}^{N}\norm{d_nh_a}{L_2(\N)}^2\\&=\sum_{n=1}^{N}\left(2\norm{e(d_nh_a)e^\bot}{L_2(\N)}^2+\norm{e^\bot(d_nh_a)e^\bot}{L_2(\N)}^2\right)\\&\le 3\varphi(e^\bot S_N(h_a)^2)\le \frac{75a^2}{4}\left(\varphi\left(1-q_N^{(a)}\right)+\varphi\left(1-q_N^{(a/4)}\right)\right).
        \end{aligned}
    \end{equation*}
    Lemma~\ref{lem:nc azuma} now yields
    \begin{equation}\label{eq:estimate of h}
        \lambda_t(h_a)\le \frac{24t^2}{25a^2}\exp\left(-\frac{2t^2}{25a^2}\right)\left(\varphi\left(1-q_N^{(a)}\right)+\varphi\left(1-q_N^{(a/4)}\right)\right),\qquad \forall\, t\ge 5a.
    \end{equation}

    We next estimate $\lambda_t(g_a)$ by \eqref{eq:estimate of h} at successive scales. Summing the differences $h_{a(k)}$ for $0\le k\le L$, we obtain
    \begin{equation*}
        g_a=\sum_{k=0}^{L}h_{a(k)}+g_{a(L+1)}.
    \end{equation*}
    Fix $s\ge10$. For $L\in\mathbb{N}$, write $sa=\left(\sum_{k=0}^{L}\frac{sa}{2^{k+1}}\right)+\frac{sa}{2^{L+1}}$=$\left(\sum_{k=0}^{L}t_k\right)+t_L$, where $t_k$ denotes $\frac{sa}{2^{k+1}}$ for all $0\le k\le L$. By \eqref{eq:distribution-property}, we have
    \begin{equation}\label{eq:decomposition of disttri of ga}
        \lambda_{sa}(g_a)\le\sum_{k=0}^{L}\lambda_{t_k}(h_{a(k)})+\lambda_{t_L}(g_{a(L+1)}).
    \end{equation}
    According to \eqref{eq:properties of g}, we yield
    \begin{equation*}
        \sum_{n=1}^{N}\left(d_ng_{a(L+1)}\right)^2\le \frac{a^2}{4^{2L+1}}
    \end{equation*}
    and hence
    \begin{equation*}
        \norm{g_{a(L+1)}}{L_\infty(\N)}\le\frac{2Na}{4^{L+1}}.
    \end{equation*}
    Choose $L$ large enough that $s2^{L+1}>2N$. Then, $t_L\ge \norm{g_{a(L+1)}}{L_\infty(\N)}$ and $\lambda_{t_L}(g_{a(L+1)})=0$. Since $s\ge10$, we have $\frac{sa}{2^{k+1}}\ge 5a(k)$ for all $k\in\mathbb{N}$. Applying \eqref{eq:estimate of h} to each $k$ in \eqref{eq:decomposition of disttri of ga} and extending the sum to infinity, we obtain
    \begin{equation}\label{eq:estimate of ga}
        \lambda_{sa}(g_a)\le \sum_{k=0}^\infty\frac{6\cdot4^ks^2}{25}e^{-\frac{4^ks^2}{50}}\left(\varphi\left(1-q_N^{(a/4^k)}\right)+\varphi\left(1-q_N^{(a/4^{k+1})}\right)\right).
    \end{equation}

    Since $q_N^{(a)}\le q_n^{(a)}$ for $1\le n\le N$, summing the identity in \eqref{eq:properties of g} over $n$ gives $q_N^{(a)}\left(f_N-g_a\right)q_N^{(a)}=0$. It follows from \eqref{eq:distribution-compression} that
    \begin{equation*}
        \lambda_{sa}(f_N)\leq\lambda_{sa}(g_a)+2\varphi(1-q_N^{(a)}).
    \end{equation*}
    Integrating this estimate gives
    \begin{equation*}
        \begin{aligned}
            \norm{f_N}{L_p(\N)}^p&=s^pp\int_{0}^{\infty}a^{p-1}\lambda_{sa}(f_N)\,da\\
            &\le s^pp\int_0^\infty a^{p-1}\lambda_{sa}(g_a)\,da+2s^pp\int_{0}^{\infty}a^{p-1}\varphi(1-q_N^{(a)})\,da\\
            &=:M_1+M_2.
        \end{aligned}
    \end{equation*}
    Proposition~\ref{prop:cuculescu}~(v) gives
    \begin{equation}\label{eq:eastimate of M2}
        M_2\le\frac{s^p2^{p/2+2}}{p-2}\norm{S_N(f)}{L_p(\N)}^p.
    \end{equation}
    To estimate $M_1$, by \eqref{eq:estimate of ga} and Proposition~\ref{prop:cuculescu}~(v), we obtain
    \begin{equation*}
        \begin{aligned}
            M_1&\le s^pp\sum_{k=0}^{\infty}\frac{6\cdot4^ks^2}{25}e^{-\frac{4^ks^2}{50}}\int_0^\infty a^{p-1}\left(\varphi\left(1-q_N^{(a/4^k)}\right)+\varphi\left(1-q_N^{(a/4^{k+1})}\right)\right)\,da\\
            &\le s^p\sum_{k=0}^{\infty}\frac{6\cdot4^{k(p+1)}s^2}{25}e^{-\frac{4^ks^2}{50}}\frac{(1+4^p)2^{p/2+1}}{p-2}\norm{S_N(f)}{L_p(\N)}^p.
        \end{aligned}
    \end{equation*}
    Taking $s=20\sqrt{p}\ge10$, this becomes
    \begin{equation*}
        M_1\le (20\sqrt{p})^p\frac{2^{p/2+1}}{p-2}\|S_N(f)\|_{L_p(\mathcal{N})}^p\cdot96p(1+4^p)\sum_{k=0}^{\infty}4^{k(p+1)}e^{-4^k\cdot8p}.
    \end{equation*}
    Let $A_k$ denote $4^{k(p+1)}e^{-4^k\cdot8p}$. For $p\ge4$ and $k\ge1$,
    \begin{equation*}
        \frac{A_k}{A_{k-1}}=4^{p+1}e^{-4^k\cdot6p}\le 4^{p+1}e^{-24p}<\frac{1}{2}.
    \end{equation*}
    Thus $A_k\le 2^{-k}A_0=2^{-k}e^{-8p}$ and $\sum_{k=0}^{\infty}A_k\le 2e^{-8p}$. It follows that
    \begin{equation*}
        96p(1+4^p)\sum_{k=0}^{\infty}4^{k(p+1)}e^{-4^k\cdot8p}\le 192p(1+4^p)e^{-8p}<1,\qquad \forall\, p\ge4.
    \end{equation*}
    Combining this bound with \eqref{eq:eastimate of M2}, we obtain
    \begin{equation*}
        \norm{f_N}{L_p(\N)}\le \left(\frac{6}{p-2}\right)^{1/p}\cdot20\sqrt{2p}\norm{S_N(f)}{L_p(\N)}\le 40\sqrt{p}\norm{S_N(f)}{L_p(\N)}.
    \end{equation*}

    For the general case, we equip $\mathbb{M}_2\bar{\otimes}\N$ with the normalized trace $(\operatorname{Tr}/2)\otimes\varphi$. For a general martingale $f=(f_n)_{n=0}^N$, set
    \begin{equation*}
        \hat{f}_n=\begin{pmatrix}
            0&f_n\\ f_n^*&0
        \end{pmatrix},\qquad 0\le n\le N.
    \end{equation*}
    Then $\hat{f}$ is a self-adjoint dyadic martingale with $d_n\hat{f}=r_n\hat{a}_n$, where $\hat{a}_n$ is defined in the same way as $\hat{f}_n$. Moreover,
    \begin{equation*}
        S_N(\hat{f})^2=\sum_{n=1}^N(d_n\hat{f})^*(d_n\hat{f})
        =\begin{pmatrix}
            S_r(f)^2&0\\0&S_c(f)^2
        \end{pmatrix}.
    \end{equation*}
    Applying the self-adjoint case to $\hat{f}$, we obtain for $p\ge4$
    \begin{equation*}
        \begin{aligned}
            \norm{f_N}{L_p(\N)}=\norm{\hat{f}_N}{L_p(\mathbb{M}_2\bar{\otimes}\N)}
            &\le 40\sqrt{p}\,\norm{S_N(\hat{f})}{L_p(\mathbb{M}_2\bar{\otimes}\N)}\\
            &=40\sqrt{p}\left(\frac{\norm{S_r(f)}{L_p(\N)}^p+\norm{S_c(f)}{L_p(\N)}^p}{2}\right)^{1/p}\\
            &\le 40\sqrt{p}\max\{\norm{S_r(f)}{L_p(\N)},\norm{S_c(f)}{L_p(\N)}\}.
        \end{aligned}
    \end{equation*}
    Finally, we complete this theorem.
\end{proof}

We conclude this section by applying Theorem~\ref{thm:main-thm} to the canonical Clifford filtration. Following Pisier and Xu~\cite{px1997}, we recall its definition. Let $\C$ be the Clifford von Neumann algebra generated by self-adjoint unitaries $(c_j)_{j\ge1}$ satisfying $c_ic_j=-c_jc_i$ for $i\ne j$. Its canonical trace $\rho$ is determined by $\rho(1)=1$ and $\rho(c_{j_1}\cdots c_{j_k})=0$ for $k\ge1$ and $j_1<\cdots<j_k$. Set $\C_0=\mathbb{C}1$ and $\C_n=W^*(c_1,\ldots,c_n)$ for $n\ge1$. The upper bound in the following corollary follows from Theorem~\ref{thm:main-thm} by the above transference argument (see Lemma~\ref{lem:transference}), while the lower bound follows from Wang's sharp result for scalar dyadic martingales~\cite{wang1991symmetric} via the embedding $r_j\mapsto\mathrm{i}c_{2j-1}c_{2j}$.

\begin{corollary}
    For every $L_p(\C,\rho)$-martingale $x=(x_n)_{n=0}^N$ relative to $(\C_n)_{n\ge0}$ with $x_0=0$, there exists a absolute constant $C$ such that
    \begin{equation*}
        \norm{x_N}{L_p(\C,\rho)}
        \le C\sqrt{p}\max\{\norm{S_c(x)}{L_p(\C,\rho)},\norm{S_r(x)}{L_p(\C,\rho)}\},
    \end{equation*}
    This order $\sqrt{p}$ is optimal.
\end{corollary}

\section{Sharp bounds for Schur multipliers of Marcinkiewicz type}\label{sec:sec4}
In this section, we prove Theorem~\ref{thm:main thm} and derive two corollaries for operator-valued functions on the $\mathbb{T}$. Let $\N$ and $T_\lambda$ be as in Section~\ref{subsec:schur transference} and let $\mathcal{I}$ be the dyadic partition of $\mathbb{Z}$ from Example~\ref{exam:operator valued littlewood paley inequality}. For $I\in\mathcal{I}$, the Schur projection $\mathcal{Q}_I$ is given by
\begin{equation}\label{eq:schur-projection}
    (\mathcal{Q}_I A)_{st}=\mathbf{1}_I(s-t)A_{st},\qquad\forall s,t\in\mathbb{Z}.
\end{equation}

The first corollary concerns Marcinkiewicz multipliers. For the Toeplitz symbol $m(i,j)=\lambda_{i-j}$, the upper bound follows from~\eqref{eq:toeplitz variation}, Theorem~\ref{thm:main thm} and Lemma~\ref{lem:transference}. For the lower bound, it suffices to take $f=g\otimes 1_{\M}$ with $g\in L_p(\mathbb{T})$ and use the scalar estimate for $B_p$ recalled in \eqref{eq:sharp-bp}.
\begin{corollary}\label{cor:marcinkiewicz fourier multiplier}
    Let $1<p<\infty$ and let $\lambda$ be a scalar sequence with $V(\lambda)<\infty$. Then
    \begin{equation*}
        \norm{T_\lambda f}{L_p(\N)}\le C(p^*)^{3/2} V(\lambda)\norm{f}{L_p(\N)}
    \end{equation*}
    for every $f\in L_p(\N)$, where $C>0$ is an absolute constant. The order $(p^*)^{3/2}$ is optimal.
\end{corollary}

Our second corollary extends Bourgain's sharp Littlewood--Paley estimates~\cite{bourgain1989}, recalled in~\eqref{eq:sharp-ap}, to the operator-valued setting. For each $I\in\mathcal{I}$, let $\mathcal{P}_I$ be the Fourier projection defined in Example~\ref{exam:operator valued littlewood paley inequality}.
\begin{corollary}\label{cor:sharp constant of littlewood-paley inequality}
    For $1<p<\infty$ and every $f\in L_p(\N)$, we have
    \begin{equation*}
        \norm{(\mathcal{P}_If)_{I\in\mathcal{I}}}{L_p(\N;\ell_2^{cr})}
        \le C_p\norm{f}{L_p(\N)}.
    \end{equation*}
    The constant $C_p$ can be chosen so that
    \begin{equation*}
        C_p\lesssim
        \begin{cases}
            (p-1)^{-3/2}, & \text{as }p\to1^+,\\[2mm]
            p, & \text{as }p\to\infty.
        \end{cases}
    \end{equation*}
    Both estimates are sharp.
\end{corollary}

We now turn to the proof of Theorem~\ref{thm:main thm}. We first establish an estimate for rectangular Schur multipliers. Let $M,N\in\mathbb{N}_+$ and $b=(b_{ij})\in\mathbb{C}^{M\times N}$. Set
\begin{equation}\label{eq:vb}
    V(b)=\max_{1\le i\le M}
    \left\{
    |b_{i1}|+\sum_{j=2}^{N}|b_{ij}-b_{i,j-1}|
    \right\}.
\end{equation}
Let $\mathcal{T}$ denote the upper triangular projection defined by
\begin{equation*}
    (\mathcal{T}A)_{ij}=A_{ij}\indicator_{\{i\le j\}}.
\end{equation*}
Since $\mathcal{T}$ is the Riesz projection associated with the upper triangular subalgebra of $\mathbb{M}_n\bar{\otimes}\M$, it follows from \cite[Theorem~1]{nacisse1998} that
\begin{equation}\label{eq:estimate of triangular operator}
    \norm{\mathcal{T}A}{L_p(\A)}
    \le Cp^*\norm{A}{L_p(\A)}
\end{equation}
for every $n\times n$ matrix $A$ with entries in $L_p(\M)$, where $1<p<\infty$ and $C$ is an absolute constant.

We next consider triangular projections with an arbitrary starting column in each row. For an $M\times N$ matrix $A$ and $\mathbf{k}=(k_i)_{i=1}^M\in\{1,\ldots,N+1\}^M$, define
\begin{equation*}
    \left(\mathcal{T}_{\mathbf{k}}(A)\right)_{ij}=A_{ij}\indicator_{\{k_i\le j\}}.
\end{equation*}
The choice $k_i=N+1$ sets the entire $i$-th row to zero. When $M=N$ and $k_i=i$ for all $i$, we recover the upper triangular projection $\mathcal{T}$.

\begin{lemma}\label{lem:generalized triangular projection}
    Let $1<p<\infty$. For every $M\times N$ matrix $A$ with entries in $L_p(\M)$ and every $\mathbf{k}\in\{1,\ldots,N+1\}^M$, we have
    \begin{equation*}
        \norm{\mathcal{T}_{\mathbf{k}}(A)}{L_p(\A)}
        \le Cp^*\norm{A}{L_p(\A)},
    \end{equation*}
    where $C$ is an absolute constant.
\end{lemma}
\begin{proof}
    We extend $A$ by zero to the block matrix
    \begin{equation}\label{eq:A value}
        \begin{pmatrix}
            0 & A\\
            0 & 0
        \end{pmatrix}.
    \end{equation}
    We label both its rows and columns by $r_1,\ldots,r_M,c_1,\ldots,c_N$ in this order. We now impose an order on the row and column labels. Start with
    \begin{equation*}
        c_1<c_2<\cdots<c_N.
    \end{equation*}
    For each $i$ with $k_i\le N$, insert $r_i$ immediately before $c_{k_i}$.
    \begin{equation*}
        \begin{gathered}
            c_1<c_2<\cdots<c_{k_i}<\cdots<c_N\\
            \Big\downarrow\mathrlap{Insert\, r_i}\\
            c_1<c_2<\cdots<r_i<c_{k_i}<\cdots<c_N
        \end{gathered}.
    \end{equation*}
    If several row labels have the same value of $k_i$, arrange them in increasing order of $i$. For instance, if $k_{i_1}=k_{i_2}\le N$ and $i_1<i_2$, we obtain the following order.
    \begin{equation*}
        \begin{gathered}
            c_1<c_2<\cdots<c_{k_{i_1}}<\cdots<c_N\\
            \Big\downarrow\mathrlap{Insert\, r_{i_1},r_{i_2}}\\
            c_1<c_2<\cdots<r_{i_1}<r_{i_2}<c_{k_{i_1}}<\cdots<c_N
        \end{gathered}.
    \end{equation*}
    If $k_i=N+1$, place $r_i$ after $c_N$, using the same convention for the order of the row labels. The resulting order satisfies
    \begin{equation}\label{eq:eq6}
        r_i<c_j\quad\Longleftrightarrow\quad j\ge k_i.
    \end{equation}

    Number the labels from $1$ to $M+N$ in the order just defined. Let $\rho_i$ and $\gamma_j$ be the numbers assigned to $r_i$ and $c_j$, respectively. By \eqref{eq:eq6},
    \begin{equation*}
        \rho_i<\gamma_j\quad\Longleftrightarrow\quad k_i\le j.
    \end{equation*}
    Rearranging the rows and columns of \eqref{eq:A value} in this order gives
    \begin{equation*}
        J(A)=\sum_{i=1}^M\sum_{j=1}^N E_{\rho_i,\gamma_j}\otimes A_{ij}.
    \end{equation*}
    Since $J(A)$ is obtained from $A$ by extending it by zero and permuting its rows and columns, unitary invariance gives
    \begin{equation*}
        \norm{J(A)}{L_p(\A)}=\norm{A}{L_p(\A)}.
    \end{equation*}
    Moreover, since $\rho_i\ne\gamma_j$ for all $i$ and $j$, we have
    \begin{equation*}
        \begin{aligned}
            \mathcal{T}(J(A))
            &=\sum_{i=1}^M\sum_{j=1}^N
            \indicator_{\{\rho_i\le\gamma_j\}}E_{\rho_i,\gamma_j}\otimes A_{ij}\\
            &=\sum_{i=1}^M\sum_{j=1}^N
            \indicator_{\{k_i\le j\}}E_{\rho_i,\gamma_j}\otimes A_{ij}=J(\mathcal{T}_{\mathbf{k}}(A)).
        \end{aligned}
    \end{equation*}
    Therefore, by \eqref{eq:estimate of triangular operator},
    \begin{equation}\label{eq:estimate of Tk}
        \begin{aligned}
            \norm{\mathcal{T}_{\mathbf{k}}(A)}{L_p(\A)}
            &=\norm{\mathcal{T}(J(A))}{L_p(\A)}\le Cp^*\norm{J(A)}{L_p(\A)}=Cp^*\norm{A}{L_p(\A)}.
        \end{aligned}
    \end{equation}
\end{proof}

We now apply Lemma~\ref{lem:generalized triangular projection} to estimate $M_b$ by averaging over the starting columns.

\begin{lemma}\label{lem:rectangular schur multiplier}
    For $1<p<\infty$ and every $M\times N$ matrix $A$ with entries in $L_p(\M)$, we have
    \begin{equation*}
        \norm{M_bA}{L_p(\A)}
        \le Cp^*V(b)\norm{A}{L_p(\A)},
    \end{equation*}
    where $V(b)$ is defined in~\eqref{eq:vb} and $C$ is an absolute constant.
\end{lemma}
\begin{proof}
    We may assume that $V(b)>0$, since otherwise $b=0$. For each $1\le i\le M$, define
    \begin{equation*}
        \Delta_{i,l}(b)=\begin{cases}
            b_{i,l}-b_{i,l-1},&\quad 2\le l\le N,\\
            b_{i,1},&\quad l=1.
        \end{cases}
    \end{equation*}
    Then, for each $1\le j\le N$, we have
    \begin{equation}\label{eq:bij}
        b_{ij}=\sum_{l=1}^{N}\Delta_{i,l}(b)\indicator_{\{l\le j\}}\quad \mbox{and}\quad \sum_{l=1}^{N}|\Delta_{i,l}(b)|\le V(b).
    \end{equation}
    Choose a random vector $\mathbf{k}=(k_1,\ldots,k_M)$ with the following marginal distributions.
    \begin{equation}\label{eq:probability}
        \mathbb{P}(k_i=l)=\begin{cases}
            \frac{|\Delta_{i,l}(b)|}{V(b)},&\quad1\le l\le N,\\
            1-\sum_{s=1}^N\frac{|\Delta_{i,s}(b)|}{V(b)},&\quad l=N+1.
        \end{cases}
    \end{equation}
    For $1\le i\le M$ and $1\le l\le N+1$, put
    \begin{equation*}
        \delta_{il}=\begin{cases}
            \displaystyle\frac{\Delta_{i,l}(b)}{|\Delta_{i,l}(b)|},
            &\quad l\le N,\ \Delta_{i,l}(b)\ne0,\\[2mm]
            0,&\quad\text{otherwise}.
        \end{cases}
    \end{equation*}
    By \eqref{eq:bij} and \eqref{eq:probability}, we have
    \begin{equation*}
        \begin{aligned}
            b_{ij}&=\sum_{l=1}^{N}\Delta_{i,l}(b)\indicator_{\{l\le j\}}=V(b)\sum_{l=1}^{N}\delta_{il}\frac{|\Delta_{i,l}(b)|}{V(b)}\indicator_{\{l\le j\}}\\
            &=V(b)\mathbb{E}\left(\delta_{ik_i}\indicator_{\{k_i\le j\}}\right).
        \end{aligned}
    \end{equation*}
    Here $\mathbb{E}$ denotes expectation with respect to $\mathbf{k}$. Set
    \begin{equation*}
        D_{\mathbf{k}}=\operatorname{diag}(\delta_{1k_1},\ldots,\delta_{Mk_M})\in\mathbb{C}^{M\times M}.
    \end{equation*}
    Then $\norm{D_{\mathbf{k}}}{L_\infty(\A)}\le1$ and
    \begin{equation*}
        M_b(A)=V(b)\mathbb{E}\left(D_{\mathbf{k}}\mathcal{T}_{\mathbf{k}}(A)\right).
    \end{equation*}
    From this equality and \eqref{eq:estimate of Tk}, we derive
    \begin{equation*}
        \norm{M_b(A)}{L_p(\A)}\le V(b)\mathbb{E}\norm{D_{\mathbf{k}}\mathcal{T}_{\mathbf{k}}(A)}{L_p(\A)}\le V(b)\mathbb{E}\norm{\mathcal{T}_{\mathbf{k}}(A)}{L_p(\A)}\le CV(b)p^*\norm{A}{L_p(\A)}.\qedhere
    \end{equation*}
\end{proof}

We use the dyadic matrix filtration on $\A$ introduced in Section~\ref{subsec:dyadic matrix filtration}, with $L=l$ and $J$ any interval of $2^l$ consecutive integers. Recall that $V(b)$ is defined in~\eqref{eq:vb} and that, for $1\le n\le l$, we have
\begin{equation}\label{eq:martingale difference}
    d_n(A)=M_{\chi_n}(A).
\end{equation}
\begin{lemma}\label{lem:vector value inequality}
    Let $b_1,\ldots,b_l\in\mathbb{C}^{N\times N}$ and set
    \begin{equation*}
        V=\max_{1\le n\le l}\left\{V(b_n),V(b_n^*)\right\}.
    \end{equation*}
    Then, for every $1<p<\infty$, every $\star\in\{c,r,cr\}$ and all $N\times N$ matrices $A_1,\ldots,A_l$ with entries in $L_p(\mathcal{M})$, we have
    \begin{equation}\label{eq:vector value inequality2}
        \left\|(M_{b_n}A_n)_{n=1}^l\right\|_{L_p(\mathcal{A};\ell_2^\star)}
        \le Cp^*V
        \left\|(A_n)_{n=1}^l\right\|_{L_p(\mathcal{A};\ell_2^\star)}.
    \end{equation}
    In addition, if
    \begin{equation*}
        \chi_nb_n=b_n,\qquad 1\le n\le l,
    \end{equation*}
    then, for $2\le p<\infty$ and any $N\times N$ matrix $A$ with entries in $L_p(\mathcal{M})$, we have
    \begin{equation}\label{eq:vector value inequality1}
        \left\|(M_{b_n}A)_{n=1}^l\right\|_{L_p(\mathcal{A};\ell_2^{cr})}
        \le CpV\|A\|_{L_p(\mathcal{A})}.
    \end{equation}
    Here $C$ is an absolute constant.
\end{lemma}
\begin{proof}
    We first prove \eqref{eq:vector value inequality2} for $\star=c$. Set
    \begin{equation*}
        (\widetilde{A})^*=(A_1^*,A_2^*,\dots,A_l^*).
    \end{equation*}
    Then $\widetilde{A}$ is a matrix of size $lN\times N$ satisfying
    \begin{equation*}
        (\widetilde{A})^*\widetilde{A}=\sum_{n=1}^{l}A_n^*A_n.
    \end{equation*}
    Therefore, we have
    \begin{equation*}
        \norm{\widetilde{A}}{L_p(\A)}=\norm{\left(A_n\right)_{n=1}^l}{L_p(\A;\ell_2^{c})}.
    \end{equation*}
    Similarly, define $\widetilde{b}\in\mathbb{C}^{lN\times N}$ by
    \begin{equation*}
        (\widetilde{b})^*=(b_1^*,\ldots,b_l^*).
    \end{equation*}
    Then,
    \begin{equation*}
        V(\widetilde{b})=\max_{1\le n\le l}V(b_n)\le V
    \end{equation*}
    and
    \begin{equation*}
        M_{\widetilde{b}}(\widetilde{A})^*=\left(M_{b_1}(A_1)^*,\ldots,M_{b_l}(A_l)^*\right).
    \end{equation*}
    By Lemma~\ref{lem:rectangular schur multiplier}, we obtain
    \begin{equation*}
        \begin{aligned}
            \norm{\left(M_{b_n}(A_n)\right)_{n=1}^l}{L_p(\A;\ell_2^{c})}
            &=\norm{M_{\tilde{b}}(\widetilde{A})}{L_p(\A)}\le Cp^*V\norm{\widetilde{A}}{L_p(\A)}=Cp^*V\norm{(A_n)_{n=1}^l}{L_p(\A;\ell_2^{c})}.
        \end{aligned}
    \end{equation*}
    The case $\star=r$ follows by taking adjoints and using the identity $(M_{b_n}A_n)^*=M_{b_n^*}(A_n^*)$. For $\star=cr$ and $p\ge2$, we take the maximum of the column and row norms. For $1<p<2$, we apply the preceding estimates to an arbitrary decomposition $A_n$ and take the infimum over all such decompositions.

    We now turn to the proof of \eqref{eq:vector value inequality1}. Since $p\in[2,\infty)$, we have $q=p/(p-1)\in(1,2]$. Let $(B_n)_{n=1}^l$ lie in the unit ball of $L_q(\A;\ell_2^{c})$. We claim that $\left(M_{b_n}(B_n)\right)_{n=1}^l$ is a martingale difference sequence. Indeed, by \eqref{eq:martingale difference} and our assumption $\chi_nb_n=b_n$, we have
    \begin{equation*}
        d_n\left(M_{b_n}(B_n)\right)=M_{\chi_n}M_{b_n}(B_n)=M_{\chi_nb_n}(B_n)=M_{b_n}(B_n).
    \end{equation*}
    By the noncommutative Burkholder--Gundy inequality \cite[Corollary~4.3]{jx2003} (see also~\cite[Remark~4.14]{jrwz2020}) and \eqref{eq:vector value inequality2} with exponent $q$, we obtain
    \begin{equation*}
        \norm{\sum_{n=1}^{l}M_{b_n}(B_n)}{L_q(\A)}\le C\norm{\left(M_{b_n}(B_n)\right)_{n=1}^l}{L_q(\A;\ell_2^{c})}\le CpV\norm{(B_n)_{n=1}^l}{L_q(\A;\ell_2^{c})}.
    \end{equation*}
    By duality, we have
    \begin{equation*}
        \begin{aligned}
            \norm{(M_{b_n}A)_{n=1}^l}{L_p(\A;\ell_2^{c})}&=\sup_{\norm{(B_n)_{n=1}^l}{L_q(\A;\ell_2^{c})}\le1}\left|(\operatorname{Tr}\otimes\tau)\left(\sum_{n=1}^{l}B_n^*(M_{b_n}A)\right)\right|\\
            &=\sup_{\norm{(B_n)_{n=1}^l}{L_q(\A;\ell_2^{c})}\le1}\left|(\operatorname{Tr}\otimes\tau)\left(\left(\sum_{n=1}^{l}M_{\bar{b}_n}B_n\right)^*A\right)\right|\\
            &\le \sup_{\norm{(B_n)_{n=1}^l}{L_q(\A;\ell_2^{c})}\le1}\norm{A}{L_p(\A)}\norm{\sum_{n=1}^{l}M_{\bar{b}_n}(B_n)}{L_q(\A)}\le CpV\norm{A}{L_p(\A)}.
        \end{aligned}
    \end{equation*}
    The row estimate follows by taking adjoints as in the proof of \eqref{eq:vector value inequality2}. We complete this proof.
\end{proof}
\begin{lemma}\label{lem:lem1}
    Let $2\le p<\infty$ and let $(A_n)_{n=1}^l$ be a sequence of $N\times N$ matrices with entries in $L_p(\mathcal{M})$ such that
    \begin{equation*}
        M_{\chi_n}A_n=A_n,\qquad 1\le n\le l.
    \end{equation*}
    Then,
    \begin{equation*}
        \norm{\sum_{n=1}^{l}A_n}{L_p(\A)}\le C\sqrt{p}\norm{(A_n)_{n=1}^l}{L_p(\A;\ell_2^{cr})}.
    \end{equation*}
\end{lemma}
\begin{proof}
    Let $(\mathcal{F}_n)_{n\ge0}$ be the standard dyadic filtration on $[0,1]$ and let $r_1,\ldots,r_l$ be the Rademacher functions introduced in Example~\ref{ex2}. Recall from Section~\ref{subsec:dyadic matrix filtration} that $\mathscr{D}_n$ denotes the family of dyadic intervals of length $2^n$ on $\mathbb{Z}$. For $1\le n\le l$, define
    \begin{equation}\label{eq:Dn}
        D_n(t)=\sum_{I\in\mathscr{D}_n}\left(P_{I_-}+r_n(t)P_{I_+}\right).
    \end{equation}
    It is easy to see that
    \begin{equation*}
        D_n^*=D_n\quad\mbox{and}\quad D_n^2=1.
    \end{equation*}
    By \eqref{eq:martingale difference decompsition} and \eqref{eq:martingale difference}, we have
    \begin{equation*}
        A_n=M_{\chi_n}A_n=\sum_{I\in\mathscr{D}_n}
        \left(P_{I_-}A_nP_{I_+}+P_{I_+}A_nP_{I_-}\right).
    \end{equation*}
    Fix $1\le n\le l$. We claim that, for every $n\le k\le l$,
    \begin{equation}\label{eq:eq7}
        D_kA_nD_k^*=
        \begin{cases}
            r_nA_n,& k=n,\\
            A_n,& k>n.
        \end{cases}
    \end{equation}
    For each $I\in\mathscr{D}_n$, \eqref{eq:Dn} gives
    \begin{equation*}
        D_nP_{I_-}=P_{I_-}\quad \mbox{and}\quad D_nP_{I_+}=r_nP_{I_+}.
    \end{equation*}
    Hence, if $k=n$, we have
    \begin{equation*}
        \begin{aligned}
            D_kA_nD_k^*&=\sum_{I\in\mathscr{D}_n}D_n
            \left(P_{I_-}A_nP_{I_+}+P_{I_+}A_nP_{I_-}\right)D_n^*\\
            &=r_n\sum_{I\in\mathscr{D}_n}\left(P_{I_-}A_nP_{I_+}+P_{I_+}A_nP_{I_-}\right)=r_nA_n.
        \end{aligned}
    \end{equation*}
    If $k>n$, each $I\in\mathscr{D}_n$ is contained in one half of a unique interval $K\in\mathscr{D}_k$. Thus
    \begin{equation*}
        D_kP_I=\begin{cases}P_I,& I\subseteq K_-,\\ r_kP_I,& I\subseteq K_+.\end{cases}
    \end{equation*}
    Since $r_k^2=1$, we have
    \begin{equation*}
        D_kP_{I_\pm}A_nP_{I_\mp}D_k^*=P_{I_\pm}A_nP_{I_\mp}
    \end{equation*}
    for each $I\in\mathscr{D}_n$. Summing over $I\in\mathscr{D}_n$ gives $D_kA_nD_k^*=A_n$. Set $U_0=1$ and $U_k=D_1\cdots D_k$ for $1\le k\le l$. Then, each $U_k$ is unitary and \eqref{eq:eq7} gives
    \begin{equation*}
        U_lA_nU_l^*=r_nU_{n-1}A_nU_{n-1}^*.
    \end{equation*}

    Put $f_0=0$ and $f_n=\sum_{k=1}^n U_lA_kU_l^*\in L_p(L_\infty([0,1])\bar{\otimes}\A)$ for $1\le n\le l$. It follows that
    \begin{equation*}
        d_nf=f_n-f_{n-1}=r_nU_{n-1}A_nU_{n-1}^*.
    \end{equation*}
    Let $P=\sum_{i=1}^{N}E_{ii}\otimes 1_{\M}$. Each $D_k$ is diagonal, and hence commutes with $P$. Thus, $PU_l(t)P$ is unitary in the finite algebra $P\A P=\mathbb{M}_N\bar{\otimes}\M$ for almost every $t\in[0,1]$. Since $PA_kP=A_k$, we have $Pf_nP=f_n$ for $0\le n\le l$. Since $A_n$ does not depend on $t$ and $U_{n-1}$ is $\mathcal{F}_{n-1}$-measurable, we have
    \begin{equation*}
        (\mathbb{E}_{n-1}\otimes\operatorname{id}_{\A})(d_nf)=\mathbb{E}_{n-1}(r_n)U_{n-1}A_nU_{n-1}^*=0.
    \end{equation*}
    Here, $\mathbb{E}_n$ denotes the conditional expectation with respect to $\mathcal{F}_n$. Hence, $f$ is a dyadic martingale with values in $L_p(P\A P)$.

    We use the restriction of $\operatorname{Tr}\otimes\tau$ to $P\A P$. Normalizing this trace multiplies every $L_p$-norm in Theorem~\ref{thm:main-thm} by the same factor $(N\tau(1))^{-1/p}$. By unitary invariance, for almost every $t\in[0,1]$, we have
    \begin{equation*}
        \begin{aligned}
            \norm{f_l(t)}{L_p(\A)}
            &=\norm{\sum_{n=1}^l A_n}{L_p(\A)},
        \end{aligned}
    \end{equation*}
    and
    \begin{equation*}
        \norm{S_c(f)(t)}{L_p(\A)}
        =\norm{\left(U_l(t)\left(\sum_{n=1}^l A_n^*A_n\right)U_l(t)^*\right)^{1/2}}{L_p(\A)}
        =\norm{\left(\sum_{n=1}^l A_n^*A_n\right)^{1/2}}{L_p(\A)}.
    \end{equation*}
    Applying the second identity to $f^*$ gives the corresponding identity for the row square function. Integrating the $p$th powers and applying Theorem~\ref{thm:main-thm}, we obtain
    \begin{equation*}
        \begin{aligned}
            \norm{\sum_{n=1}^l A_n}{L_p(\A)}
            &=\norm{f_l}{L_p(L_\infty([0,1])\bar{\otimes}P\A P)}\\
            &\le C\sqrt{p}\max\{
            \norm{S_c(f)}{L_p(L_\infty([0,1])\bar{\otimes}P\A P)},
            \norm{S_r(f)}{L_p(L_\infty([0,1])\bar{\otimes}P\A P)}\}\\
            &=C\sqrt{p}\,\norm{(A_n)_{n=1}^l}{L_p(\A;\ell_2^{cr})}.
        \end{aligned}
    \end{equation*}
    We complete this proof.
\end{proof}
Combining Lemmas~\ref{lem:vector value inequality} and~\ref{lem:lem1}, we obtain the following proposition.
\begin{proposition}\label{prop:vector value inequality}
    Let $2\le p<\infty$ and retain the notation and assumptions of Lemma~\ref{lem:vector value inequality}. Then, we have
    \begin{equation*}
        \norm{\sum_{n=1}^{l}M_{b_n}A}{L_p(\A)}\le Cp^{3/2}V\norm{A}{L_p(\A)},
    \end{equation*}
    and
    \begin{equation*}
        \norm{\sum_{n=1}^{l}M_{b_n}A_n}{L_p(\A)}\le Cp^{3/2}V\norm{(A_n)_{n=1}^l}{L_p(\A;\ell_2^{cr})}.
    \end{equation*}
\end{proposition}
Choose an integer $l\ge2$ such that $N-1<2^{l-1}$ and let $a$ be uniformly distributed on $\{0,1,\ldots,2^l-1\}$. For $1\le n\le l$, let $\mathscr{D}_n$ and $\chi_n$ correspond to the unshifted dyadic grid on $\mathbb{Z}$ as in Section~\ref{subsec:dyadic matrix filtration}. Set
\begin{equation*}
    \mathscr{D}_n^a=\{a+I:I\in\mathscr{D}_n\}
    \quad\mbox{and}\quad
    \chi_n^a(i,j)=\chi_n(i-a,j-a).
\end{equation*}
For each $I_a\in\mathscr{D}_n^a$, let $I_a^-$ and $I_a^+$ denote its left and right halves, respectively.
\begin{lemma}\label{lem:estimate of variation}
    Let $m:\mathbb{Z}^2\to\mathbb{C}$ satisfy the Marcinkiewicz condition \eqref{eq:marcinkiewicz condition}. For $1\le n\le l$, define $b_n^a,b_{n,\pm}^a\in\mathbb{C}^{N\times N}$ as follows. Set $b_1^a=b_{1,\pm}^a=0$. For $1\le k<l$ and $1\le i,j\le N$, put
    \begin{equation}\label{eq:bk}
        b_{k+1}^a(i,j)=
        \begin{cases}
            \displaystyle
            \frac{2^{k+1}}{|i-j|}
            m(i,j)\chi_{k+1}^a(i,j),
            & i-j\in J_k,\\[2mm]
            0,&\text{otherwise},
        \end{cases}
    \end{equation}
    and
    \begin{equation*}
        b_{k+1,\pm}^a(i,j)
        =b_{k+1}^a(i,j)\mathbf{1}_{I_k^\pm}(i-j).
    \end{equation*}
    Then the following assertions hold.

    \begin{enumerate}[\rm (i)]
        \item For each $1\le k<l$, we have
            \begin{equation}\label{eq:eq11}
            \mathbb{E}_a b_{k+1}^a(i,j)
            =m(i,j)\mathbf{1}_{J_k}(i-j)
        \end{equation}
            and
            \begin{equation}\label{eq:eq12}
            \mathbb{E}_a b_{k+1,\pm}^a(i,j)
            =m(i,j)\mathbf{1}_{I_k^\pm}(i-j).
        \end{equation}
            In particular,
            \begin{equation}\label{eq:eq13}
            \mathbb{E}_a\left(\sum_{n=1}^l b_n^a(i,j)\right)
            =m(i,j)\mathbf{1}_{\{i\ne j\}}.
        \end{equation}
        \item For every $a\in\{0,1,\ldots,2^l-1\}$ and $1\le n\le l$, each matrix $b\in\{b_n^a,b_{n,+}^a,b_{n,-}^a\}$ satisfies
            \begin{equation*}
            \chi_n^ab=b
        \end{equation*}
            and
            \begin{equation}\label{eq:14}
            \max\{V(b),V(b^*)\}\le CV(m),
        \end{equation}
            where $C$ is an absolute constant.
    \end{enumerate}
\end{lemma}
\begin{proof}
    \begin{enumerate}[\rm (i)]
        \item Since \eqref{eq:eq12} follows from \eqref{eq:eq11} by restriction to $I_k^\pm$, it suffices to prove \eqref{eq:eq11}. The identity is immediate if $i-j\notin J_k$. Suppose first that $i-j\in J_k$ and $i>j$. Then
            \begin{equation*}
            2^{k-1}\le i-j<2^k.
        \end{equation*}
            Since $i>j$, we have $\chi_{k+1}^a(i,j)=1$ if and only if there exists $I_a\in\mathscr{D}_{k+1}^a$ such that
            \begin{equation*}
            i\in I_a^+\quad\mbox{and}\quad j\in I_a^-.
        \end{equation*}
            For $I_a=[a+s2^{k+1},a+(s+1)2^{k+1})\cap\mathbb{Z}$, the first integer in $I_a^+$ is $a+s2^{k+1}+2^k$. Since $i-j<2^k$, the two inclusions are equivalent to
            \begin{equation*}
            j<a+s2^{k+1}+2^k\le i.
        \end{equation*}
            Hence,
            \begin{equation*}
            \chi_{k+1}^a(i,j)=1
            \quad\Longleftrightarrow\quad
            a\equiv t-2^k\pmod{2^{k+1}}
            \quad\mbox{for some }t\in\{j+1,\ldots,i\}.
        \end{equation*}
            These $i-j$ residue classes are distinct modulo $2^{k+1}$. Since $2^{k+1}\mid 2^l$, each contains exactly $2^{l-k-1}$ elements of $\{0,1,\ldots,2^l-1\}$. Thus
            \begin{equation*}
            \begin{aligned}
                \mathbb{E}_a\chi_{k+1}^a(i,j)
                &=\mathbb{P}_a(\chi_{k+1}^a(i,j)=1)\\
                &=\frac{2^{l-k-1}(i-j)}{2^l}=\frac{i-j}{2^{k+1}}.
            \end{aligned}
        \end{equation*}
            It follows from \eqref{eq:bk} that
            \begin{equation*}
            \begin{aligned}
                \mathbb{E}_ab_{k+1}^a(i,j)&=\frac{2^{k+1}}{(i-j)}m(i,j)\mathbb{E}_a\left(\chi_{k+1}^a(i,j)\right)=m(i,j).
            \end{aligned}
        \end{equation*}
            For $i<j$, the same argument applies with $i$ and $j$ interchanged in $\chi_{k+1}^a$. This proves \eqref{eq:eq11}. Since $b_1^a=0$, we obtain
            \begin{equation*}
            \begin{aligned}
                \mathbb{E}_a\left(\sum_{n=1}^l b_n^a(i,j)\right)
                &=m(i,j)\sum_{n=1}^{l-1}\indicator_{J_n}(i-j)=m(i,j)\mathbf{1}_{\{i\ne j\}}.
            \end{aligned}
        \end{equation*}
            The last equality follows from $|i-j|\le N-1<2^{l-1}$. This proves (i).

        \item The identity $\chi_n^a b=b$ follows from $(\chi_n^a)^2=\chi_n^a$. To prove \eqref{eq:14}, we first consider $b_{k+1}^a$. Fix $a$, $1\le k<l$ and $1\le i\le N$. Let $\mathbb{I}$ be the unique interval in $\mathscr{D}_{k+1}^a$ containing $i$. Then
            \begin{equation*}
            \chi_{k+1}^a(i,j)=\begin{cases}
                \indicator_{\mathbb{I}_+}(j),&\quad i\in\mathbb{I}_-,\\\indicator_{\mathbb{I}_-}(j),&\quad i\in\mathbb{I}_+.
            \end{cases}
        \end{equation*}
            Suppose first that $i\in\mathbb{I}_-$. By \eqref{eq:bk}, the $i$-th row of $b_{k+1}^a$ is supported in the integer interval
            \begin{equation*}
            \mathbb{I}_+\cap[i+2^{k-1},i+2^k)\cap\{1,\ldots,N\}.
        \end{equation*}
            If this interval is empty, the row has zero variation. Otherwise, write it as $\{\alpha,\ldots,\beta\}$. Then
            \begin{equation*}
            b_{k+1}^a(i,j)=\begin{cases}
                w_jm(i,j),&\quad \alpha\le j\le \beta,\\
                0,&\quad \mbox{otherwise},
            \end{cases}
        \end{equation*}
            where $w_j=2^{k+1}/|j-i|$. Since $\{w_j\}_j$ is monotone and satisfy $2<w_j\le4$, we have
            \begin{equation*}
            \sum_{j=\alpha}^{\beta-1}|w_{j+1}-w_j|=|w_\beta-w_\alpha|<2.
        \end{equation*}
            By \eqref{eq:vb}, we have
            \begin{equation*}
            \begin{aligned}
                V(b_{k+1}^a(i,\cdot))&\le
                |b_{k+1}^a(i,\alpha)|+|b_{k+1}^a(i,\beta)|+\sum_{j=\alpha}^{\beta-1}|b_{k+1}^a(i,j+1)-b_{k+1}^a(i,j)|\\
                &=w_\alpha|m(i,\alpha)|+w_\beta| m(i,\beta)|+\sum_{j=\alpha}^{\beta-1}|w_{j+1}m(i,j+1)-w_jm(i,j)|.
            \end{aligned}
        \end{equation*}
            Note that for each $\alpha\le j\le \beta-1$,
            \begin{equation*}
            \begin{aligned}
                w_{j+1}m(i,j+1)-w_jm(i,j)=w_{j+1}\left(m(i,j+1)-m(i,j)\right)+\left(w_{j+1}-w_j\right)m(i,j).
            \end{aligned}
        \end{equation*}
            Consequently, we have
            \begin{equation*}
            \begin{aligned}
                &\sum_{j=\alpha}^{\beta-1}|w_{j+1}m(i,j+1)-w_jm(i,j)|\\
                \le&\sum_{j=\alpha}^{\beta-1}\Big(w_{j+1}|m(i,j+1)-m(i,j)|+|w_{j+1}-w_j||m(i,j)|\Big)\\
                \le&4\sum_{j=\alpha}^{\beta-1}|m(i,j+1)-m(i,j)|+|w_\beta-w_\alpha|\norm{m}{\ell_\infty(\mathbb{Z}^2)}.
            \end{aligned}
        \end{equation*}
            It follows that
            \begin{equation*}
            V(b_{k+1}^a(i,\cdot))\le
            4\sum_{j=\alpha}^{\beta-1}
            |m(i,j+1)-m(i,j)|
            +2\max\{w_\alpha,w_\beta\}\|m\|_{\ell_\infty(\mathbb{Z}^2)}.
        \end{equation*}
            According to Marcinkiewicz condition \eqref{eq:marcinkiewicz condition}, we have
            \begin{equation*}
            V(b_{k+1}^a(i,\cdot))\le 4V_2(m)+8\norm{m}{\ell_\infty(\mathbb{Z}^2)}.
        \end{equation*}
            The same argument applies when $i\in\mathbb{I}_+$. Taking the maximum over $i$ and applying the same argument to the adjoint, with $V_1(m)$ in place of $V_2(m)$, we obtain
            \begin{equation*}
            \max\left\{V(b_{k+1}^a),V((b_{k+1}^a)^*)\right\}\le 8V(m).
        \end{equation*}
            The same estimates hold for $b_{k+1,\pm}^a$, since each row and each column of these matrices is either zero or agrees with the corresponding row or column of $b_{k+1}^a$. We complete this proof.
    \end{enumerate}
\end{proof}

\begin{proof}[Proof of Theorem~\ref{thm:main thm}]
    Let $2\le p<\infty$ and let $A$ be finitely supported. By unitary invariance of the $L_p(\A)$-norm and the invariance of $V(m)$ under diagonal translations, we may assume that $A$ is supported in $\{1,\ldots,N\}^2$ for some $N$. For the off-diagonal part, we combine \eqref{eq:eq13}, Proposition~\ref{prop:vector value inequality} and Lemma~\ref{lem:estimate of variation} to obtain
    \begin{equation*}
        \begin{aligned}
            \norm{M_{m\indicator_{\{i\neq j\}}}A}{L_p(\A)}&\le \mathbb{E}_a\norm{\sum_{n=1}^{l}M_{b_n^a}A}{L_p(\A)}\\
            &\le Cp^{3/2}\mathbb{E}_a
            \left(\max_{1\le n\le l}
            \{V(b_n^a),V((b_n^a)^*)\}\right)\|A\|_{L_p(\A)}\\
            &\le Cp^{3/2}V(m)\|A\|_{L_p(\A)}.
        \end{aligned}
    \end{equation*}
    For the diagonal part, note that
    \begin{equation*}
        M_{m\indicator_{\{i=j\}}}(A)=\operatorname{diag}\left\{m(1,1),m(2,2),\dots,m(N,N)\right\}\mathscr{E}_0(A).
    \end{equation*}
    Then, we have
    \begin{equation*}
        \norm{M_{m\indicator_{\{i=j\}}}(A)}{L_p(\A)}\le\norm{m}{\ell_\infty(\mathbb{Z}^2)}\norm{\mathscr{E}_0(A)}{L_p(\A)}\le CV(m)\norm{A}{L_p(\A)}.
    \end{equation*}
    Combining the two estimates gives the desired bound with a constant independent of $N$. The case $1<p<2$ follows by duality. We complete this proof.
\end{proof}

Recall from~\eqref{eq:schur-projection} that, for each $I\in\mathcal{I}$, $\mathcal{Q}_I$ is the Schur projection with symbol $(s,t)\mapsto\mathbf{1}_I(s-t)$.
\begin{proposition}\label{prop:vector value inequality-bourgain}
    Let $2\le p<\infty$. For any $N\times N$ matrix $A$ with entries in $L_p(\M)$ and any finitely supported family $(A_I)_{I\in\mathcal{I}}$ of such matrices, we have
    \begin{equation*}
        \norm{(\mathcal{Q}_IA)_{I\in\mathcal{I}}}{L_p(\A;\ell_2^{cr})}\le Cp\norm{A}{L_p(\A)},
    \end{equation*}
    and
    \begin{equation*}
        \norm{\sum_{I\in\mathcal{I}}\mathcal{Q}_IA_I}{L_p(\A)}
        \le Cp^{3/2}\norm{(A_I)_{I\in\mathcal{I}}}{L_p(\A;\ell_2^{cr})}.
    \end{equation*}
\end{proposition}
\begin{proof}
    Since $\mathcal{Q}_{I_0}=\mathscr{E}_0$ is contractive on $L_p(\A)$, it suffices to consider the positive and negative frequency intervals separately. Choose $l\ge2$ such that $N-1<2^{l-1}$. For either choice of sign and $1\le k<l$, taking $m\equiv1$ in \eqref{eq:eq12} gives
    \begin{equation*}
        \mathcal{Q}_{I_k^\pm}A=\mathbb{E}_a\left(M_{b_{k+1,\pm}^a}A\right).
    \end{equation*}
    As a consequence,
    \begin{equation*}
        \begin{aligned}
            \norm{(\mathcal{Q}_{I_k^\pm}A)_{k=1}^{l-1}}{L_p(\A;\ell_2^{cr})}&=\norm{\left(\mathbb{E}_a\left(M_{b_{k+1,\pm}^a}A\right)\right)_{k=1}^{l-1}}{L_p(\A;\ell_2^{cr})}\\
            &\le \mathbb{E}_a\norm{\left(M_{b_{k+1,\pm}^a}A\right)_{k=1}^{l-1}}{L_p(\A;\ell_2^{cr})}\le Cp\norm{A}{L_p(\A)}.
        \end{aligned}
    \end{equation*}
    Since $V(m)=1$, the last inequality follows from \eqref{eq:vector value inequality1} and \eqref{eq:14}. Similarly, the second inequality in Proposition~\ref{prop:vector value inequality} gives
    \begin{equation*}
        \begin{aligned}
            \left\|\sum_{k=1}^{l-1}
            \mathcal{Q}_{I_k^\pm}A_{I_k^\pm}\right\|_{L_p(\A)}
            &\le\mathbb{E}_a
            \left\|\sum_{k=1}^{l-1}
            M_{b_{k+1,\pm}^a}A_{I_k^\pm}\right\|_{L_p(\A)}\\
            &\le Cp^{3/2}
            \|(A_{I_k^\pm})_{k=1}^{l-1}\|_{L_p(\mathcal{A};\ell_2^{cr})}.
        \end{aligned}
    \end{equation*}
    We complete this proof.
\end{proof}

\begin{proof}[Proof of Corollary~\ref{cor:sharp constant of littlewood-paley inequality}]
    Thanks to Bourgain’s seminal work \cite[Theorem~1 and Theorem~2]{bourgain1989}, it suffices to establish an upper bound for $C_p$. As $p\to1^{+}$, the upper bound follows directly from Theorem~\ref{thm:main thm}, the noncommutative Khintchine inequality \cite{lustPiquardPisier1991} and Fourier--Schur transference \cite[Theorem~2.1]{nr2011}.

    It remains to prove that $C_p\lesssim p$ for $2\le p<\infty$. By density, it suffices to consider trigonometric polynomials $f$ with coefficients in $L_p(\mathcal{M})$. Since
    \begin{equation*}
        \mathcal{Q}_I T_N(f)=T_N(\mathcal{P}_I f)
    \end{equation*}
    for every $I\in\mathcal{I}$, it follows from Lemma~\ref{lem:transference} and the first inequality of Proposition~\ref{prop:vector value inequality-bourgain} that
    \begin{equation*}
        \begin{aligned}
            \|(\mathcal{P}_I f)_{I\in\mathcal{I}}\|_{L_p(\mathcal{N};\ell_2^{cr})}
            &=\lim_{N\to\infty}N^{-1/p}
            \|(\mathcal{Q}_I T_N(f))_{I\in\mathcal{I}}\|_{L_p(\mathcal{A};\ell_2^{cr})}\\
            &\le Cp\lim_{N\to\infty}N^{-1/p}
            \|T_N(f)\|_{L_p(\mathcal{A})}=Cp\|f\|_{L_p(\mathcal{N})}.
        \end{aligned}
    \end{equation*}
    We finish this corollary.
\end{proof}

\begin{remark}
    The upper bounds in Theorems~\ref{thm:main thm} and~\ref{thm:main-thm}, as well as those in Corollaries~\ref{cor:marcinkiewicz fourier multiplier} and~\ref{cor:sharp constant of littlewood-paley inequality}, remain valid with the same constants when the coefficient algebra $\M$ carries a normal faithful semifinite trace $\tau$. Indeed, let $(e_\alpha)$ be an increasing net of projections in $\M$ with $\tau(e_\alpha)<\infty$ and $e_\alpha\uparrow1$. For $1\le p<\infty$, we have $e_\alpha x e_\alpha\to x$ in $L_p(\M)$ for every $x\in L_p(\M)$. Compressing each coefficient in this way commutes with the dyadic conditional expectations on $[0,1]$ and with the Schur and Fourier multipliers. For finite dyadic martingales, finitely supported matrices and trigonometric polynomials, only finitely many coefficients occur, so the column and row norms also converge. The assertion follows by applying the estimates in $e_\alpha\M e_\alpha$, passing to the limit and using density.
\end{remark}

\noindent\textbf{Acknowledgements.}
The authors acknowledge the use of generative AI tools to develop part of the mathematical arguments in this article.

\makeatletter
\renewcommand{\@biblabel}[1]{#1.}
\makeatother
\providecommand{\bysame}{\leavevmode\hbox to3em{\hrulefill}\thinspace}
\providecommand{\MR}{\relax\ifhmode\unskip\space\fi MR }
\providecommand{\MRhref}[2]{%
  \href{http://www.ams.org/mathscinet-getitem?mr=#1}{#2}
}
\providecommand{\href}[2]{#2}

\end{document}